\RequirePackage{fix-cm}
\documentclass[sn-mathphys-num]{sn-jnl}% Math and Physical Sciences Numbered Reference Style

\usepackage{graphicx}%
\usepackage{multirow}%
\usepackage{amsmath,amssymb,amsfonts}%
\usepackage{amsthm}%
\usepackage[title]{appendix}%
\usepackage{xcolor}%
\usepackage{textcomp}%
\usepackage{manyfoot}%
\usepackage{booktabs}%
\usepackage{algorithm}%
\usepackage{algorithmicx}%
\usepackage{algpseudocode}%
\usepackage{listings}%
\usepackage{float}
\usepackage{mathtools}%
\let\orcidlogo\relax% the class defines \orcidlogo with Orcidlogo.eps; orcidlink draws it
\usepackage{orcidlink}%
\def\R{\mathbb{R}}

\theoremstyle{plain}%
\newtheorem{theorem}{Theorem}
\newtheorem{lemma}{Lemma}
\newtheorem{assumption}{Assumption}%  meant for continuous numbers
\newtheorem{proposition}[theorem]{Proposition}%

\theoremstyle{remark}%
\newtheorem{remark}{Remark}%

\theoremstyle{definition}%
\newtheorem{definition}{Definition}%

\begin{document}

\title[A Proximal Block Coordinate Descent Method for Composite Multiobjective Optimization in the H\"older Setting]{A Proximal Block Coordinate Descent Method for Composite Multiobjective Optimization in the H\"older Setting}

\author*[1]{\fnm{V. S.} \sur{Amaral}\,\orcidlink{0000-0002-3912-4049}}\email{vitalianoamaral@ufpi.edu.br}

\author[2]{\fnm{P. B.} \sur{Assunção}\,\orcidlink{0000-0002-6824-0049}}\email{pedro.filho@ifg.edu.br}

\author[3]{\fnm{E. H. M.} \sur{Krulikovski}\,\orcidlink{0000-0002-3374-9232}}\email{evelin.krulikovski@ufpr.br}
\author[4]{\fnm{D. R.} \sur{Souza}\,\orcidlink{0000-0002-1786-1005}}\email{souzadanilo@ufg.br}

\affil[1]{\orgdiv{Department of Mathematics}, \orgname{Federal University of Piau\'{i}}, \orgaddress{\street{Dirce Oliveira}, \city{Teresina}, \postcode{64048-550}, \state{Piau\'{i}}, \country{Brazil}}}

\affil[2]{\orgdiv{Department of Academic Areas}, \orgname{Federal Institute of Goiás, Goiânia Oeste Campus}, \orgaddress{\street{Rua RF 17, Quinhão 1, Fazenda Santa Rita}, \city{Goiânia}, \postcode{74371-219}, \state{Goiás}, \country{Brazil}}}

\affil[3]{\orgdiv{Department of Mathematics}, \orgname{Federal University of Paran\'a}, \orgaddress{\street{R. Evaristo F. Ferreira da Costa}, \city{Curitiba}, \postcode{81530-015}, \state{Paran\'a}, \country{Brazil}}}

\affil[4]{\orgdiv{Institute of Innovation in Management}, \orgname{Federal University of Goi\'as}, \orgaddress{\street{SQ 16, Quadra 02, Lote 54, Centro}, \city{Cidade Ocidental}, \postcode{72880-590}, \state{Goi\'as}, \country{Brazil}}}

\abstract{We present a proximal block coordinate descent method for composite multiobjective optimization problems in which each objective function is the sum of a continuously differentiable function, whose gradient is H\"older continuous with an exponent that may differ among the objectives, and a proper,
lower semicontinuous, convex function, not necessarily differentiable, which allows, for instance, convex constraints. At each iteration, the method computes a step on a single block of variables by minimizing the maximum of regularized models of the objectives, followed by an Armijo-type line search that requires no knowledge of the
H\"older constants. Since, in the multiobjective setting, Pareto criticality with respect to every block does not imply Pareto criticality, the method resorts to a full-space step, in all the variables,
whenever all block steps are small, and this step also provides the stopping test. We prove that the method finds an $\varepsilon$-Pareto critical point in at most
$\mathcal{O}\left(\varepsilon^{-(\beta+1)/\beta}\right)$ iterations, where $\beta$ is the smallest H\"older exponent among the objectives. This bound
matches, in order, those known for H\"older and Lipschitz smoothness in both the scalar and the multiobjective settings, each stated for its own criticality measure. Our measure, the norm of the full-space proximal gradient step scaled by the regularization parameter, reduces to the usual one in the smooth unconstrained case. Numerical experiments on composite problems with up to $5000$ variables, with box constraints and $\ell_1$ terms, show that the method reaches $\varepsilon$-Pareto critical points with about two evaluations of the objectives per iteration and that, compared with the multiobjective proximal gradient method with the same line search, it requires less work, measured in passes through the data, on regression problems that couple the variables, with or without $\ell_1$ terms, especially when the gradients are only H\"older continuous, and brings no gain on separable problems.}



\maketitle

\section{Introduction}\label{sec:int}
Optimization problems with multiple objectives are common in several areas, such as engineering, telecommunications, and game theory (see, for example, \cite{Belton2002Multiple}, \cite{Stewart2008RealWorld}, and \cite{Miettinen1998Nonlinear}). These types of problems involve the simultaneous minimization of multiple objective functions, and it is rarely possible to find a common minimizer for all objectives. To characterize the solution of a multiobjective optimization problem, the concept of Pareto optimality is employed. A point is Pareto optimal if none of the objective functions can be improved without worsening at least one of the others.

A common way to compute Pareto-optimal solutions is to extend optimization methods developed for scalar problems to the multiobjective setting. An important milestone in this direction was the steepest descent method proposed in \cite{Fliege2000Steepest} for unconstrained multiobjective optimization. Since then, many extensions and new algorithmic ideas have been developed, together with important theoretical advances (see, for instance, \cite{BelloCruz2013Subgradient}, \cite{Fliege2019Complexity}, and \cite{Fukuda2013Inexact}). The increasing interest in multiobjective optimization has led to several other contributions, including \cite{Amaral2026PartiallyDerivativeFree}, \cite{Calderon2022HighOrder}, \cite{Tanabe2023Accelerated}, \cite{Assuncao2025Generalized}, and \cite{Tanabe2019Proximal}.

In this work, we develop a block coordinate descent method to solve the composite multiobjective optimization problem
\begin{equation}\label{P1}
	\min_{x \in \mathbb{R}^n}F(x),
\end{equation}
where $F:\R^n\to(\R\cup\{+\infty\})^m$ is given by $F(x)=(F_1(x),\ldots,F_m(x))$, with
$$
F_j\coloneqq f_j+h_j,\qquad j\in\mathcal{J}\coloneqq\{1,\ldots,m\},
$$
where $f_j:\R^n\to\R$ is continuously differentiable and
$$
h_j=\widetilde{h}_j+\delta_{\mathcal{C}},\qquad j\in\mathcal{J}.
$$
Here, each $\widetilde{h}_j:\R^n\to\R$ is convex and finite-valued, $\mathcal{C}\subseteq\R^n$ is a nonempty closed convex set common to all components, and $\delta_{\mathcal{C}}:\R^n\to\R\cup\{+\infty\}$ is its indicator function, defined by
$$
\delta_{\mathcal{C}}(x)=
\begin{cases}
0,&x\in \mathcal{C},\\
+\infty,&x\notin \mathcal{C}.
\end{cases}
$$
Consequently, each $h_j$ is proper, lower semicontinuous, and convex, but not necessarily differentiable. The effective domain of $F$ is
$$
\operatorname{dom}F\coloneqq\left\{x\in\R^n\mid 
F_j(x)<+\infty\text{ for every }j\in\mathcal{J}\right\}=\mathcal{C}.
$$
This formulation includes unconstrained problems when $\mathcal{C}=\R^n$ and incorporates convex constraints through $\delta_{\mathcal{C}}$. When $\widetilde{h}_j\equiv0$ for all $j\in\mathcal{J}$, each $h_j$ is the indicator function $\delta_{\mathcal{C}}$, and Problem~\eqref{P1} reduces to the minimization of $(f_1,\ldots,f_m)$ over $\mathcal{C}$.

Block coordinate descent (BCD) methods update only one block (or a subset) of the variables at each iteration, which can reduce the cost of each iteration when the number of variables is large. For many years, they received relatively little attention from the optimization community due to their limited practical performance. This scenario has changed considerably over the last few decades, driven by the emergence of large-scale optimization problems, and BCD methods have proven effective in solving high-dimensional problems with moderate accuracy (see, for example, \cite{Amaral2026Flexible}, \cite{Amaral2025Partially}, \cite{Amaral2022Complexity}, \cite{Beck2013Convergence}, \cite{Birgin2022Block}, \cite{Lopes2019Accelerating}, \cite{Chorobura2023Random}, \cite{Maia2025Randomized}, and \cite{Wright2015Coordinate}). Wright~\cite{Wright2015Coordinate} surveys coordinate descent methods, mostly for convex objectives and with an emphasis on problem structures that arise in machine learning, covering randomized, cyclic, accelerated, and parallel variants. For the cyclic variant, the convergence rates are those established by Beck and Tetruashvili~\cite{Beck2013Convergence}, who proved sublinear (and, under strong convexity, linear) rates for a cyclic block coordinate gradient projection method. 

For smooth, possibly nonconvex, box-constrained optimization, Amaral et al.~\cite{Amaral2022Complexity} proved a worst-case complexity of $O(\varepsilon^{-(p+1)})$ iterations to obtain an $\varepsilon$-stationary point with a higher-order regularized BCD method. Under H\"older continuity, Maia and Gutman~\cite{Maia2025Randomized} established convergence rates of randomized BCD methods for block-wise H\"older smooth functions in the nonconvex, convex, and strongly convex settings, including linear convergence in the strongly convex case when the H\"older exponent satisfies $\gamma=1$, and Amaral et al.~\cite{Amaral2026Flexible} introduced a block coordinate framework for unconstrained optimization with H\"older continuous gradients, based on quadratic regularization, with a unified acceptance criterion and a practical measure of approximate stationarity, that accommodates different block selection strategies while preserving the worst-case iteration complexity of classical single-block approaches.

Block decomposition has received little attention in multiobjective optimization. Tran and Vicente \cite{Tran2026Stochastic} proposed a stochastic method that alternates between the objective functions and the blocks of variables. Each update involves a single objective and a single block, and a prescribed number of stochastic gradient steps is allocated to each objective. Convergence rates are established in convex, nonconvex, and Polyak--{\L}ojasiewicz settings under Lipschitz continuity of the gradients. Its steps, however, do not follow a descent direction common to all the objectives. Calder\'on et al.~\cite{Calderon2026Block} proposed a block coordinate descent method for unconstrained multiobjective problems with possibly nonconvex objectives and H\"older continuous gradients, in which each block step is a descent direction common to all the objectives, obtained by minimizing the maximum of regularized quadratic models. They showed that Pareto criticality with respect to each block does not imply Pareto criticality, so that a step in all the variables, which they call a joint step, is performed when none of the blockwise criticality measures exceeds the tolerance. They established a complexity bound of $\mathcal{O}(\varepsilon^{-(\beta+1)/\beta})$ iterations, as well as bounds on the numbers of function and gradient evaluations. In contrast with \cite{Calderon2026Block,Tran2026Stochastic}, we consider the composite problem \eqref{P1}, in which each objective is the sum of a function with H\"older continuous gradient and a convex, possibly nonsmooth and extended-valued function, which allows, for instance, convex constraints.

In this work, we propose a proximal block coordinate descent method for Problem~\eqref{P1}, called ProxBCD (Algorithm~\ref{alg:bcdcrq}). As discussed by Amaral et al.~\cite{Amaral2026PartiallyDerivativeFree} and Calder\'{o}n et al.~\cite{Calderon2022HighOrder}, a point $x^{k+1}$ at which every $F_j$ is sufficiently smaller than at the current iterate $x^k$ can be obtained by defining an approximate model for each $F_j(x)-F_j(x^k)$ around $x^k$ and approximately minimizing the maximum of these models. Our method partitions the variables into blocks and takes as a block step the solution of the subproblem of the multiobjective proximal gradient method of Tanabe et al.~\cite{Tanabe2019Proximal} restricted to the variables of one block (Section~\ref{preliminary}). With a fixed regularization parameter, an Armijo-type backtracking line search along this step, which requires no knowledge of the H\"older constants, yields a sufficient reduction in all the objectives. With a single block, the method reduces to that of \cite{Tanabe2019Proximal} with this line search. The extension to several blocks is not direct. As observed by Calder\'on et al.~\cite{Calderon2026Block} for smooth unconstrained problems, a point at which every block step vanishes need not be Pareto critical, since each block may be critical with a different convex combination of the objectives (Remark~\ref{rem:blockwise}). Therefore, when the steps of all blocks are small, the method computes the full-space step in all the variables. If this step is also small, the current point is $\varepsilon$-Pareto critical. Otherwise, the method performs an Armijo-type line search along it, after which the blocks can be redefined, for instance, according to the components of that step. This full-space step plays the same role as the joint step of \cite{Calderon2026Block}. Our method differs from theirs in the composite objectives, in the use of a fixed regularization parameter combined with an Armijo-type line search instead of regularization parameters adjusted until a sufficient decrease is obtained, and in the possibility of redefining the blocks after each full-space step. 

Assuming that the gradients of the functions $f_j$ satisfy a H\"older condition and that the functions $h_j$ are as above, we prove that the proposed algorithm requires at most $
\mathcal{O}\left(\varepsilon^{-(\beta+1)/\beta}\right)
$ iterations to compute an $\varepsilon$-Pareto critical point, where $\beta=\min\{\beta_j:j\in\mathcal{J}\}$ and $\beta_j$ denotes the H\"{o}lder exponent of $\nabla f_j$. The number of evaluations of $F$ has the same order. This complexity bound matches, in order, the first-order complexity established by Calder\'on et al.~\cite{Calderon2022HighOrder} and by Pinheiro and Grapiglia~\cite{Pinheiro2025Universal}, and it is consistent with the bound of Amaral et al.~\cite{Amaral2026PartiallyDerivativeFree}. Furthermore, when $m=1$, our result also agrees with the first-order complexity obtained by Mart\'{\i}nez~\cite{Martinez2017HighOrder}. These comparisons concern the order in $\varepsilon$, each bound being stated for the criticality measure of its own method. Our measure, $\rho\|d_\rho(x)\|$, reduces to the usual measure $\|d_1(x)\|$ in the smooth unconstrained case (Remark~\ref{rem:smooth}) and, in the composite case, also certifies approximate criticality in terms of subdifferentials at the point $x+d_\rho(x)$ (Proposition~\ref{prop:certificate}). When all the gradients are Lipschitz continuous, the order $\mathcal{O}(\varepsilon^{-2})$ is also the one that follows from the convergence rate of the multiobjective proximal gradient method established by Tanabe et al.~\cite{Tanabe2023Rates} (see the end of Section~\ref{complexidaeq}).

The remainder of this paper is organized as follows. In Section \ref{preliminary}, we present the notation, the subproblems that define the block and full-space steps, and the characterization of Pareto criticality in terms of these steps. In Section \ref{sec:method}, we describe the method and prove that it is well defined. Section \ref{complexidaeq} is dedicated to the worst-case complexity analysis of the method and to the comparison with existing results. In Section~\ref{sec:numerical}, we present applications and numerical experiments. Finally, in Section \ref{sec12}, we discuss the conclusions of the study.

\section{Preliminaries}\label{preliminary}
Throughout this text, $\langle \cdot, \cdot \rangle$ denotes the usual inner product, and $\|\cdot\|$ the Euclidean norm.
 Let $\mathcal{P}=\{\mathcal{B}_1,\dots,\mathcal{B}_q\}$ be a partition of $\{1,\dots,n\}$ into nonempty blocks, not necessarily formed by consecutive indices, with $n_i\coloneqq|\mathcal{B}_i|$, so that $n_1+\cdots+n_q=n$. The matrix $U_i\in\mathbb{R}^{n\times n_i}$ consists of the columns of the identity matrix $I_n$ indexed by $\mathcal{B}_i$, so that
$$
U_i^TU_i=I_{n_i},\qquad U_i^TU_l=0\ \text{for } i\neq l,\qquad \sum_{i=1}^qU_iU_i^T=I_n.
$$
For $v\in\mathbb{R}^n$, $v_{(i)}\coloneqq U_i^Tv$ collects the components of $v$ indexed by $\mathcal{B}_i$, and the \emph{partial gradient} of $g:\mathbb{R}^n\to\mathbb{R}$ is $\nabla_{(i)}g(x)\coloneqq U_i^T\nabla g(x)$. The sets $\mathbb{R}_+$ and $\mathbb{R}_{++}$ represent the sets of nonnegative and positive real numbers, respectively, and
\[\mathbb{R}^m_+ \coloneqq \{ u \in \mathbb{R}^m \mid u_j \geq 0,\ \forall j \in \mathcal{J} \}
\quad \text{and} \quad
\mathbb{R}^m_{++} \coloneqq \{ u \in \mathbb{R}^m \mid u_j > 0,\ \forall j \in \mathcal{J} \}.\]
If $u, v \in \mathbb{R}^{m}$, then $v \leq u$ means that $u-v \in \mathbb{R}^{m}_{+}$, and $v< u$ means that $u-v \in \mathbb{R}^{m}_{++}$.
\begin{definition}[{\cite{Fliege2009Newtons}}]
	We say that
$x^*\in\operatorname{dom}F$ is a Pareto optimal or efficient solution to Problem~\eqref{P1} if there does not exist $x\in\operatorname{dom}F$ such that
$$F(x)\leq F(x^*)\mbox{ and } F(x)\neq F(x^*).$$
We say that $x^* \in \operatorname{dom}F$ is a weakly Pareto optimal point for Problem~\eqref{P1} if there does not exist $x \in \operatorname{dom}F$ such that $F(x) < F(x^*)$.
\end{definition}
\begin{definition}[{\cite[Section~2]{Tanabe2019Proximal}}]\label{def:stationary}
A point $x^*\in\operatorname{dom}F$ is Pareto critical for Problem~\eqref{P1} if
$$
\max_{j\in\mathcal{J}}F_j'(x^*;d)\geq0\qquad\text{for all }d\in\mathbb{R}^n,
$$
where $F_j'(x;d)\coloneqq\lim_{t\searrow0}\big(F_j(x+td)-F_j(x)\big)/t$. Given a block $\mathcal{B}_i$, we say that $x^*$ is Pareto critical with respect to block $\mathcal{B}_i$ if
$$
\max_{j\in\mathcal{J}}F_j'(x^*;U_is)\geq0\qquad\text{for all }s\in\mathbb{R}^{n_i},
$$
and \emph{blockwise Pareto critical} if this holds for every block of the partition.
\end{definition}

Clearly, every weakly Pareto optimal point is Pareto critical. Conversely, if every $F_j$ is convex, then every Pareto critical point is weakly Pareto optimal, and if every $F_j$ is strictly convex, then every Pareto critical point is Pareto optimal \cite[Lemma~2.2]{Tanabe2019Proximal}.

For $x\in\operatorname{dom}F$, $\rho>0$, and a block $\mathcal{B}_i$, let $s_i(x;\rho)\in\mathbb{R}^{n_i}$ and $d_\rho(x)\in\mathbb{R}^n$ denote the unique solutions of
\begin{equation}\label{probminmax}
\min_{s\in\mathbb{R}^{n_i}}\max_{j\in\mathcal{J}}\left\{\langle\nabla_{(i)}f_j(x),s\rangle+h_j(x+U_is)-h_j(x)\right\}+\frac{\rho}{2}\|s\|^2
\end{equation}
and
\begin{equation}\label{probminmaxfull}
  \min_{d\in\mathbb{R}^{n}}\max_{j\in\mathcal{J}}\left\{\langle\nabla f_j(x),d\rangle+h_j(x+d)-h_j(x)\right\}+\frac{\rho}{2}\|d\|^2,
\end{equation}
respectively. Since $x\in\operatorname{dom}F$, the objective functions of both problems are proper, lower semicontinuous, and $\rho$-strongly convex. Hence, their solutions exist and are unique \cite[Remark~3.1(2)]{Tanabe2019Proximal}. Problem \eqref{probminmaxfull} is the subproblem of the proximal gradient method of \cite{Tanabe2019Proximal}, and \eqref{probminmax} is its restriction to the variables of block $\mathcal{B}_i$.

By \cite[Lemma~3.2(1)--(2)]{Tanabe2019Proximal}, for every $\rho>0$, $x^*$ is Pareto critical if and only if $d_\rho(x^*)=0$. Applying the same result to the functions $G_j(y)\coloneqq F_j(x^*+U_iy)$, $y\in\mathbb{R}^{n_i}$, $j\in\mathcal{J}$, whose smooth parts $y\mapsto f_j(x^*+U_iy)$ are continuously differentiable with gradient $\nabla_{(i)}f_j(x^*)$ at $y=0$ and whose nonsmooth parts $y\mapsto h_j(x^*+U_iy)$ are proper, convex, and lower semicontinuous, we obtain that $x^*$ is Pareto critical with respect to $\mathcal{B}_i$ if and only if $s_i(x^*;\rho)=0$. Indeed, $G_j'(0;s)=F_j'(x^*;U_is)$ for all $s\in\mathbb{R}^{n_i}$, and the subproblem of \cite{Tanabe2019Proximal} for $G=(G_1,\ldots,G_m)$ at $y=0$ is \eqref{probminmax} with $x=x^*$.

\begin{definition}\label{def:epscritical}
Given $\varepsilon\geq0$ and $\rho>0$, we say that $x\in\operatorname{dom}F$ is $\varepsilon$-Pareto critical for Problem~\eqref{P1} if $\rho\|d_\rho(x)\|\leq\varepsilon.$
\end{definition}
\begin{remark}\label{rem:smooth}
Consider the smooth unconstrained case, that is, $\widetilde{h}_j\equiv0$ for all $j\in\mathcal{J}$ and $\mathcal{C}=\mathbb{R}^n$. The change of variables $d=d'/\rho$ in \eqref{probminmaxfull} shows that $d_\rho(x)=d_1(x)/\rho$, where $d_1(x)$ is the multiobjective steepest descent direction \cite[eq.~(1)]{Fliege2019Complexity}. Hence, $\rho\|d_\rho(x)\|=\|d_1(x)\|$ for every $\rho>0$. In this case, Definition~\ref{def:epscritical} does not depend on $\rho$, and $\|d_1(x)\|$ is the measure of first-order criticality whose decrease rate is established in \cite[Theorem~3.1]{Fliege2019Complexity}. Moreover, $d_1(x)=-\sum_{j\in\mathcal{J}}\lambda_j\nabla f_j(x)$ for some $\lambda\in\mathbb{R}^m_+$ with $\sum_{j\in\mathcal{J}}\lambda_j=1$ \cite[eqs.~(4)--(5)]{Fliege2019Complexity}.
\end{remark}
\begin{remark}\label{rem:blockwise}
As observed by Calder\'on et al.~\cite{Calderon2026Block} for smooth unconstrained problems, blockwise Pareto criticality does not imply Pareto criticality in multiobjective optimization. For instance, let $n=m=2$, $\widetilde{h}_j\equiv0$, $j=1,2$, $\mathcal{C}=\mathbb{R}^2$, let the blocks be $\mathcal{B}_1=\{1\}$ and $\mathcal{B}_2=\{2\}$, and
$$
  F_1(x)=\tfrac{1}{2}(x_1+1)^2+\tfrac{1}{2}(x_2+1)^2,\qquad
  F_2(x)=\tfrac{1}{2}(x_1-1)^2+(x_2-1)^2 .
$$
At $x=0$, we have $\nabla F_1(0)=(1,1)$ and $\nabla F_2(0)=(-1,-2)$. Along block $\mathcal{B}_1$, that is, for $d=se_1$, the directional derivatives of $F_1$ and $F_2$ are $s$ and $-s$. Along block $\mathcal{B}_2$, for $d=se_2$, they are $s$ and $-2s$. In both cases, one of them is nonnegative for every $s\in\mathbb{R}$, so $x=0$ is blockwise Pareto critical. However, for $d=(-3,2)$, we have $F_1'(0;d)=-1$ and $F_2'(0;d)=-1$, so $x=0$ is not Pareto critical. Each block is critical with a different combination of objectives, whereas Pareto criticality requires a direction that decreases both objectives simultaneously, and such a direction involves both blocks.

Consequently, at $x=0$, every block step vanishes, $s_1(0;\rho)=s_2(0;\rho)=0$, while $d_\rho(0)\neq0$. A block method that stops when all block steps are small may therefore terminate at points that are not Pareto critical. This motivates two features of the method proposed below. Its stopping test is based on the full-space step $d_\rho$, and it takes a step along $d_\rho$ when this step is not small.
\end{remark}

\section{Proposed method}\label{sec:method}
We present the proposed method for solving Problem~\eqref{P1} in Algorithm~\ref{alg:bcdcrq}. At each iteration, a block step $s_i(x^k;\rho)$ is computed, and if it is not too small, an Armijo-type line search along it yields the next iterate. If all block steps are small, the method resorts to the full-space step $d_\rho(x^k)$, which is used either to stop or, when it is not small, as the direction of the line search. After such a step, the partition into blocks may be redefined.

\begin{algorithm}[H]
\caption{Proximal Block Coordinate Descent Method (ProxBCD)}\label{alg:bcdcrq}
\smallskip
\noindent
Let $x^0\in\operatorname{dom}F$, $\varepsilon\in(0,1)$, $\alpha\in(0,1)$ and $\rho>0$. Choose a partition $\mathcal{P}=\{\mathcal{B}_1,\dots,\mathcal{B}_q\}$ of $\{1,\dots,n\}$ into $q$ nonempty blocks and, for each $i$, let $U_i\in\mathbb{R}^{n\times n_i}$, with $n_i\coloneqq|\mathcal{B}_i|$, be the matrix formed by the columns of $I_n$ indexed by $\mathcal{B}_i$. Set $k\leftarrow0$ and $t_{-1}\leftarrow\tfrac12$.

\smallskip

\noindent\textbf{Step 1:} Set $\Omega\leftarrow\{1,\dots,q\}$.
\smallskip

\noindent\textbf{Step 2:} Choose $i\in\Omega$. (The choice is free; for instance, one may use the cyclic order.)
\smallskip

\noindent\textbf{Step 3:} Compute $s_{(i)}^k\coloneqq s_i(x^k;\rho)$, the solution of
$$\min_{s\in\mathbb{R}^{n_i}}\max_{j\in\mathcal{J}}\left\{\langle\nabla_{(i)}f_j(x^k),s\rangle+h_j(x^k+U_is)-h_j(x^k)\right\}+\frac{\rho}{2}\|s\|^2.$$
If $\rho\|s_{(i)}^k\|\geq\varepsilon$, set $v^k\coloneqq U_is_{(i)}^k$ and go to Step~5. Otherwise, go to Step~4.
\smallskip

\noindent\textbf{Step 4:} Set $\Omega\leftarrow\Omega\setminus\{i\}$. If $\Omega=\emptyset$, go to Step~6. Otherwise, return to Step~2.
\smallskip

\noindent\textbf{Step 5:} Compute
$$\theta_k\coloneqq\max_{j\in\mathcal{J}}\left\{\langle\nabla f_j(x^k),v^k\rangle+h_j(x^k+v^k)-h_j(x^k)\right\},$$
set $\bar t_k\coloneqq\min\{1,2t_{k-1}\}$, and let $t_k$ be the largest $t\in\{\bar t_k,\bar t_k/2,\bar t_k/4,\dots\}$ such that
\begin{equation}\label{decF}
F_j(x^k+tv^k)\leq F_j(x^k)+\alpha\,t\,\theta_k\quad\text{for all }j\in\mathcal{J}.
\end{equation}
Set $x^{k+1}=x^k+t_kv^k$. If $v^k=d^k$, $\mathcal{P}$ may be redefined, possibly changing $q$ and the block sizes, with $U_i$ and $n_i$ updated accordingly. Set $k\leftarrow k+1$ and go to Step~1.
\smallskip

\noindent\textbf{Step 6:} Compute $d^k\coloneqq d_\rho(x^k)$, the solution of
$$\min_{d\in\mathbb{R}^{n}}\max_{j\in\mathcal{J}}\left\{\langle\nabla f_j(x^k),d\rangle+h_j(x^k+d)-h_j(x^k)\right\}+\frac{\rho}{2}\|d\|^2.$$
If $\rho\|d^k\|\leq\varepsilon$, stop: $x^k$ is an $\varepsilon$-Pareto critical point. Otherwise, set $v^k\coloneqq d^k$ and go to Step~5.
\end{algorithm}

The acceptance test \eqref{decF} is an Armijo-type condition along the direction  $v^k$, which is either $U_is^k_{(i)}$ or $d^k$. In Lemma~\ref{lem:armijo} below, we demonstrate that $\theta_k\leq-\rho\|v^k\|^2<0$ whenever Step~5 is reached, ensuring that the backtracking procedure terminates after a finite number of reductions of $t$. The parameter $\alpha$ sets the fraction of the decrease predicted by $\theta_k$ that each objective must achieve. Values close to $1$ make the test more stringent and may require more reductions of $t$. The parameter $\rho$ is fixed and controls the length of the direction. The test $\rho\|s^k_{(i)}\|\geq\varepsilon$ in Step 3 merely determines whether the block $\mathcal{B}_i$ can provide sufficient progress. For the reason given in Remark~\ref{rem:blockwise}, the stopping decision is made in Step~6, based on the full-space step.

Algorithm~\ref{alg:bcdcrq} is flexible in the choice of the blocks. After a step along $d^k$, the partition may be kept or redefined, possibly with a different number of blocks and different block sizes. Since the analysis relies only on $\rho\|v^k\|\geq\varepsilon$ for every accepted step and on global smoothness constants, all results hold for any such choice. For $\varepsilon=0$, Definition~\ref{def:epscritical} reduces to Pareto criticality, whereas Algorithm~\ref{alg:bcdcrq} takes $\varepsilon\in(0,1)$. Positivity ensures that every step taken is nonzero (Lemma~\ref{lem:armijo}), and $\varepsilon<1$ is used only in the proof of Lemma~\ref{lem:decr-unif}, to compare powers of $\varepsilon$.

\begin{figure}[!htbp]
\centering
\includegraphics[width=\textwidth]{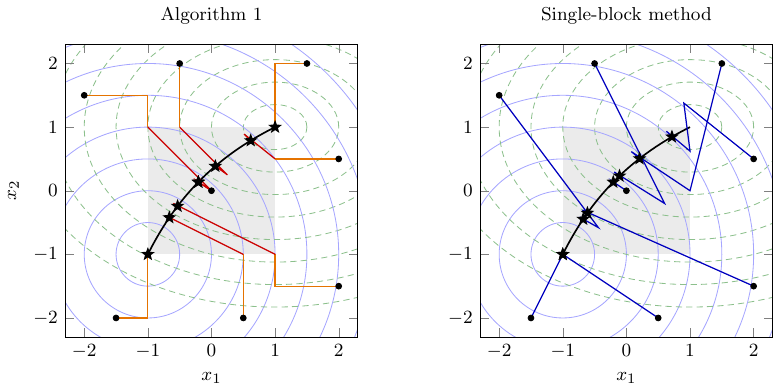}
\caption{Iterates of Algorithm~\ref{alg:bcdcrq} with the blocks $\{1\}$ and $\{2\}$ (left) and of the single-block method (right) on the problem of Remark~\ref{rem:blockwise}, from the same eight starting points (dots) to the final iterates (stars). Block steps are shown in orange, full-space steps in red, and steps of the single-block method in blue. The thick black curve is the set of Pareto critical points, and the shaded square is the box $[-1,1]^2$, all of whose points are blockwise Pareto critical. The solid and dashed thin curves are level sets of $F_1$ and $F_2$, respectively.}\label{fig:paths}
\end{figure}

Figure~\ref{fig:paths} illustrates Remark~\ref{rem:blockwise}. It shows the iterates of Algorithm~\ref{alg:bcdcrq} with the blocks $\mathcal{B}_1$ and $\mathcal{B}_2$, and of the single-block method, that is, the same method with $q=1$, for which every step is a full-space step, from eight starting points, with $\rho=1$, $\alpha=10^{-4}$ and $\varepsilon=10^{-6}$. In this problem, every point of the box $[-1,1]^2$ is blockwise Pareto critical, since there the partial derivatives of $F_1$ and $F_2$ with respect to each variable do not have the same sign, whereas the Pareto critical points form only the curve that joins $(-1,-1)$ and $(1,1)$, the minimizers of $F_1$ and $F_2$. From the starting points outside the box, one or two block steps, which move parallel to the coordinate axes, bring the iterate to the box. There, the block steps are small, and all the remaining steps, up to $14$ per run, are full-space steps.

In the remainder of this section, we show that Algorithm~\ref{alg:bcdcrq} is well defined, that is, that each of its steps can be performed, that none of its inner loops runs indefinitely, and that it stops only at $\varepsilon$-Pareto critical points. Most works on BCD methods assume Lipschitz continuity of the gradient of the objective function (see, for example, \cite{Birgin2022Block,Wright2015Coordinate}). H\"older continuity was considered in \cite{Maia2025Randomized} for randomized BCD methods and in \cite{Amaral2026Flexible} for a flexible BCD method for scalar optimization. For the well-definedness and for the complexity analysis below, we impose the following H\"older continuity assumption, which Remark~\ref{rem:a1q} relaxes to a set containing the points used by the method.

\begin{assumption}\label{a1q}
	For each $j\in \mathcal{J}$, there are $L_j>0$ and $\beta_j\in (0,1]$ such that
	\begin{equation*}
		f_j(y)\leq f_j(x)+\langle \nabla f_j(x),y-x\rangle + \dfrac{L_j}{\beta_j+1} \|y-x\|^{\beta_j+1}
	\end{equation*}
	holds for all $x,y\in \R^n$.

\end{assumption}

Assumption~\ref{a1q} holds if the gradients of $f_j$ satisfy the H\"older condition with constants $\beta_j$ and $L_j$, that is, for every $j\in \mathcal{J}$,
\begin{equation}\label{eq:holder}\tag{H}
	\|\nabla f_j(y)-\nabla f_j(x)\|\leq L_j \|y-x\|^{\beta_j}, \quad \forall\,x,y\in \R^{n},
\end{equation}
see, e.g., \cite[Lemma~1]{Yashtini2016Global}.

\begin{remark}\label{rem:a1q}
Assumption~\ref{a1q} is used only with $x=x^k$, $y=x^k+tv^k$, and $t\in(0,1]$ (Lemmas~\ref{lem:armijo} and~\ref{lem:decr-unif}). Hence, it suffices that it holds for all $x,y$ in a convex set containing these points. For instance, if $f_j=s_j+r_j$, where $s_j$ has an $L_{s_j}$-Lipschitz continuous gradient and $r_j$ has a gradient that is $M_j$-H\"older continuous with exponent $\beta_j$, then, by \cite[Lemma~1]{Yashtini2016Global},
$$
f_j(y)\leq f_j(x)+\langle\nabla f_j(x),y-x\rangle+\frac{L_{s_j}}{2}\|y-x\|^2+\frac{M_j}{\beta_j+1}\|y-x\|^{\beta_j+1},\quad\forall\,x,y\in\R^n.
$$
If $\|y-x\|\leq D$, then $\|y-x\|^2\leq D^{1-\beta_j}\|y-x\|^{\beta_j+1}$. Therefore, Assumption~\ref{a1q} holds for all $x,y$ in any convex set with diameter at most $D$, with $L_j=(\beta_j+1)L_{s_j}D^{1-\beta_j}/2+M_j$. In particular, when $\beta_j<1$, a quadratic function whose Hessian has a positive eigenvalue does not satisfy Assumption~\ref{a1q} on the whole $\R^n$, since $f_j(y)-f_j(x)-\langle\nabla f_j(x),y-x\rangle$ grows quadratically in $\|y-x\|$ along a corresponding eigenvector. Such functions are covered when $\mathcal{C}$ is bounded. Indeed, by Theorem~\ref{teo:welldef}(a) and Lemma~\ref{lem:armijo}, $x^k$ and $x^k+v^k$ belong to $\mathcal{C}$ (the parts of their proofs used here, namely the induction in Theorem~\ref{teo:welldef}(a) and the inequality $\theta_k\leq-\rho\|v^k\|^2$, do not use Assumption~\ref{a1q}), hence so does $x^k+tv^k$ for $t\in[0,1]$, and one can take $D$ as the diameter of $\mathcal{C}$. When $\mathcal{C}$ is unbounded, it suffices that these points lie in a bounded convex set. By the monotonicity of the objectives (Theorem~\ref{teo:welldef}(b)), the iterates lie in the level set $\{x\in\operatorname{dom}F\mid F(x)\leq F(x^0)\}$, so a bounded level set contains the iterates, although not necessarily the points $x^k+v^k$. When $\beta_j=1$, functions with Lipschitz continuous gradients satisfy Assumption~\ref{a1q} globally.
\end{remark}

    \begin{lemma}\label{lem:armijo}
        Suppose that Assumption~\ref{a1q} holds, and let $v^k$ be defined in Step~3 or in Step~6, so that $\rho\|v^k\|\geq\varepsilon$. Then, $\theta_k\leq-\rho\|v^k\|^2<0$, and the Armijo condition \eqref{decF} is satisfied for all $t\in(0,1]$ such that
     $$
  t^{\beta_j}\leq\frac{(1-\alpha)(1+\beta_j)\,\rho\,\|v^k\|^{1-\beta_j}}{L_j},\qquad j\in\mathcal{J}.
$$
In particular, Step~5 terminates after finitely many reductions of $t$, and
$$
  t_k\geq\min\left\{\bar t_k,\ \frac{1}{2}\min_{j\in\mathcal{J}}\left(\frac{(1-\alpha)(1+\beta_j)\,\rho\,\|v^k\|^{1-\beta_j}}{L_j}\right)^{1/\beta_j}\right\}.
$$
    \end{lemma}
    \begin{proof}
        We consider the case $v^k=U_is^k_{(i)}$, in which $\theta_i^k\coloneqq\theta_k$. The case $v^k=d^k$ is identical, with $U_i$ replaced by $I_n$ and $s^k_{(i)}$ replaced by $d^k$. Let $\psi(s)\coloneqq\max_{j\in\mathcal{J}}\{\langle\nabla_{(i)}f_j(x^k),s\rangle+h_j(x^k+U_is)-h_j(x^k)\}+\frac{\rho}{2}\|s\|^2$ be the objective function of \eqref{probminmax} with $x=x^k$, so that $\theta_i^k=\psi(s^k_{(i)})-\frac{\rho}{2}\|s^k_{(i)}\|^2$. Since $\psi$ is $\rho$-strongly convex, $s^k_{(i)}$ is its minimizer, and $\psi(0)=0$, we have
$$
0=\psi(0)\geq\psi(s^k_{(i)})+\frac{\rho}{2}\|s^k_{(i)}\|^2=\theta_i^k+\rho\|s^k_{(i)}\|^2,
$$
which means $\theta_i^k\leq-\rho\|s^k_{(i)}\|^2$. Since $\rho\|s^k_{(i)}\|\geq\varepsilon>0$, it follows that $s^k_{(i)}\neq0$ and $\theta_i^k<0$. In particular, $\theta_i^k$ is finite, so $x^k+U_is^k_{(i)}\in\operatorname{dom}h_j$ for all $j$.

Let $t\in(0,1]$ and $j\in\mathcal{J}$. Since $x^k$ and $x^k+U_is^k_{(i)}$ belong to $\operatorname{dom}h_j$ and $h_j$ is convex, we have
$$
h_j(x^k+tU_is^k_{(i)})\leq h_j(x^k)+t\big(h_j(x^k+U_is^k_{(i)})-h_j(x^k)\big),
$$
and, by Assumption~\ref{a1q},
$$
f_j(x^k+tU_is^k_{(i)})\leq f_j(x^k)+t\langle\nabla_{(i)}f_j(x^k),s^k_{(i)}\rangle+\frac{L_j}{1+\beta_j}t^{1+\beta_j}\|s^k_{(i)}\|^{1+\beta_j}.
$$
Adding the last two inequalities together and using the definition of $\theta_i^k$, we have
$$
  F_j(x^k+tU_is^k_{(i)})\leq F_j(x^k)+t\,\theta_i^k+\frac{L_j}{1+\beta_j}t^{1+\beta_j}\|s^k_{(i)}\|^{1+\beta_j}.
$$
Hence, \eqref{decF} holds whenever $t\,\theta_i^k+\frac{L_j}{1+\beta_j}t^{1+\beta_j}\|s^k_{(i)}\|^{1+\beta_j}\leq \alpha t\,\theta_i^k.$ Since $\theta_i^k\leq-\rho\|s^k_{(i)}\|^2$, it suffices that
$$
  \frac{L_j}{1+\beta_j}t^{\beta_j}\|s^k_{(i)}\|^{1+\beta_j}\leq(1-\alpha)\,\rho\|s^k_{(i)}\|^2,
$$
which is equivalent to
$$
  t^{\beta_j}\leq\frac{(1-\alpha)(1+\beta_j)\,\rho\,\|s^k_{(i)}\|^{1-\beta_j}}{L_j},\qquad j\in\mathcal{J}.
$$
Since $t$ is halved at each reduction, the accepted value $t_k$ is either equal to  $\bar t_k$ or, at the very least, equal to half of the largest $t$ that satisfies this condition for all $j$, which provides the lower bound for $t_k$. Therefore, Step 5 terminates after a finite number of reductions of $t$, and
$$
t_k\geq\min\left\{\bar t_k,\ \frac{1}{2}\min_{j\in\mathcal{J}}\left(\frac{(1-\alpha)(1+\beta_j)\,\rho\,\|s^k_{(i)}\|^{1-\beta_j}}{L_j}\right)^{1/\beta_j}\right\}.
$$
    \end{proof}

\begin{remark}\label{rem:blockconstants}
The proof of Lemma~\ref{lem:armijo} uses Assumption~\ref{a1q} only along the direction $v^k$. Hence, when $v^k=U_is^k_{(i)}$ is a block step, it suffices that, for each
$j\in\mathcal{J}$, there exist $L_{j,i}>0$ and $\beta_{j,i}\in(0,1]$ such that
\begin{equation}\label{eq:blockholder}
  f_j(x+U_is)\leq f_j(x)+\langle\nabla_{(i)}f_j(x),s\rangle
  +\frac{L_{j,i}}{1+\beta_{j,i}}\|s\|^{1+\beta_{j,i}},
  \qquad x\in\R^n,\ s\in\R^{n_i},
\end{equation}
which holds, for instance, if
$\|\nabla_{(i)}f_j(x+U_is)-\nabla_{(i)}f_j(x)\|\leq L_{j,i}\|s\|^{\beta_{j,i}}$ for all
$x$ and $s$ \cite[Lemma~1]{Yashtini2016Global}. Since $\|U_is\|=\|s\|$,
Assumption~\ref{a1q} implies \eqref{eq:blockholder} with $L_{j,i}=L_j$ and
$\beta_{j,i}=\beta_j$, but the block constants $L_{j,i}$ may be much smaller than
$L_j$. Repeating the proof of Lemma~\ref{lem:armijo} with \eqref{eq:blockholder}, we
obtain that, for a block step,
$$
  t_k\geq\min\left\{\bar t_k,\ \frac{1}{2}\min_{j\in\mathcal{J}}
  \left(\frac{(1-\alpha)(1+\beta_{j,i})\,\rho\,\|s^k_{(i)}\|^{1-\beta_{j,i}}}
  {L_{j,i}}\right)^{1/\beta_{j,i}}\right\}.
$$
Thus, the second term of this lower bound depends only on the smoothness of the
objectives with respect to the variables of $\mathcal{B}_i$, whereas the lower bound
for a step along $d^k$ involves the global constants $L_j$ and exponents $\beta_j$.
The first term, $\bar t_k=\min\{1,2t_{k-1}\}$, depends on the step size accepted at
the previous iteration, which may have been taken along another block or along
$d^{k-1}$. Since the step size can at most double from one iteration to the next, a
small step size accepted along one block also limits the step sizes of the following
iterations, whatever their blocks. Moreover, a block step requires only the partial gradients
$\nabla_{(i)}f_j(x^k)$ instead of the full gradients. Since the block selection in
Step~2 is arbitrary, Theorem~\ref{complexity} is stated with the global constants,
which cover every block. Complexity bounds in terms of the block constants, for
instance with randomized block selection or blockwise regularization parameters, are
a subject for future research.
\end{remark}
We can now show that Algorithm~\ref{alg:bcdcrq} is well defined.

\begin{theorem}\label{teo:welldef}
Suppose that Assumption~\ref{a1q} holds. Then Algorithm~\ref{alg:bcdcrq} is well defined, and the following statements hold.
\begin{enumerate}
  \item[(a)] Each iterate belongs to $\operatorname{dom}F$, and the subproblems in Steps~3 and~6 have unique solutions.
  \item[(b)] Step~5 terminates after a finite number of reductions of $t$, and the accepted point satisfies $F_j(x^{k+1})<F_j(x^k)$ for all $j\in\mathcal{J}$.
  \item[(c)] Starting from any iterate $x^k$, the algorithm either terminates or computes $x^{k+1}$ after solving at most $q$ subproblems in Step~3 and at most one subproblem in Step~6.
\item[(d)] If the algorithm terminates at $x^k$, then $x^k$ is $\varepsilon$-Pareto critical.
\end{enumerate}
\end{theorem}
\begin{proof}
    \begin{enumerate}
       \item[(a)] We proceed by induction on $k$. By the choice of $x^0$ in Algorithm~\ref{alg:bcdcrq}, $x^0\in\operatorname{dom}F$. Suppose that $x^k\in\operatorname{dom}F$. Then $h_j(x^k)$ is finite for all $j$, so the objective functions of \eqref{probminmax} and \eqref{probminmaxfull}, with $x=x^k$, are proper, lower semicontinuous, and $\rho$-strongly convex, and the subproblems in Steps~3 and~6 have unique solutions \cite[Remark~3.1]{Tanabe2019Proximal}. If a step is accepted in Step~5, Lemma~\ref{lem:armijo} gives $x^k+v^k\in\operatorname{dom}h_j$ for all $j$. Since $x^{k+1}=(1-t_k)x^k+t_k(x^k+v^k)$ with $t_k\in(0,1]$ is a convex combination of two points of the convex set $\operatorname{dom}h_j$, we get $x^{k+1}\in\operatorname{dom}h_j$ for all $j$, that is, $x^{k+1}\in\operatorname{dom}F=\bigcap_{j\in\mathcal{J}}\operatorname{dom}h_j$.
       \item[(b)] Step~5 is reached only if $\rho\|v^k\|\geq\varepsilon$. By Lemma~\ref{lem:armijo}, the backtracking terminates, and $\theta_k<0$. Since $t_k>0$, the Armijo condition \eqref{decF} gives $F_j(x^{k+1})\leq F_j(x^k)+\alpha t_k\theta_k<F_j(x^k)$ for all $j$.
       \item[(c)] Fix an iterate $x^k$ and consider the pass that starts at Step~1. Each visit to Steps~2 and~3 either sends the algorithm to Step~5, where, by item~(b), a step is accepted after finitely many reductions of $t$, or removes an index from $\Omega$ in Step~4. Since $\Omega$ has at most $q$ elements, after at most $q$ visits, either a step is accepted, or $\Omega=\emptyset$ and Step~6 is reached. In the latter case, the algorithm either stops or goes to Step~5 with $v^k=d^k$, where, by item~(b), $x^{k+1}$ is obtained after finitely many reductions of $t$.
       \item[(d)] The algorithm only terminates at Step 6 when $\rho\|d_\rho(x^k)\|\leq\varepsilon$, which constitutes the definition of an $\varepsilon$-Pareto critical point (see Definition~\ref{def:epscritical}).
    \end{enumerate}
\end{proof}
Note that the method does not require any knowledge of the H\"older constants, since the step size is determined by the Armijo line search.

\section{Worst-case complexity analysis}\label{complexidaeq}
In this section, we show that Algorithm~\ref{alg:bcdcrq} stops after at most a multiple of $\varepsilon^{-(1+\beta)/\beta}$ iterations, where $\beta=\min_{j\in\mathcal{J}}\beta_j$, and that the number of evaluations of $F$ has the same order.

The following lemma gives a lower bound, independent of $k$, on the decrease of every objective at each step accepted in Step~5.

\begin{lemma}\label{lem:decr-unif}
Suppose that Assumption~\ref{a1q} holds, and let $\beta\coloneqq\min_{j\in\mathcal{J}}\beta_j$ and $c_j\coloneqq(1-\alpha)(1+\beta_j)/L_j$ for $j\in\mathcal{J}$. If $x^{k+1}$ is computed in Step~5, then
\begin{equation}\label{est-Dec}
 F_j(x^{k+1})\leq F_j(x^k)-\alpha\min\Big\{\frac{1}{\rho},\ \frac{1}{2}\min_{{l}\in\mathcal{J}}c_{{l}}^{1/\beta_{{l}}}\Big\}\,\varepsilon^{(1+\beta)/\beta},\qquad j\in\mathcal{J}.
\end{equation}

\end{lemma}
\begin{proof}
    Since Step~5 is reached only from Step~3 or Step~6, we have $\rho\|v^k\|\geq\varepsilon$. Using \eqref{decF} and $\theta_k\leq-\rho\|v^k\|^2<0$ (see Lemma~\ref{lem:armijo}), we obtain
\begin{equation}\label{est-D}
F_j(x^{k+1})\leq F_j(x^k)+\alpha t_k\theta_k\leq F_j(x^k)-\alpha\,t_k\,\rho\|v^k\|^2,\qquad j\in\mathcal{J}.
\end{equation}
By Lemma~\ref{lem:armijo} and $\rho\|v^k\|\geq\varepsilon$, we have $t_k\geq\min\{\bar t_k,T/2\}$, where
$$
T\coloneqq\min_{j\in\mathcal{J}}\left(\frac{(1-\alpha)(1+\beta_j)\,\rho^{\beta_j}\,\varepsilon^{1-\beta_j}}{L_j}\right)^{1/\beta_j}.
$$
If $t_{k-1}\geq\min\{\frac12,\frac T2\}$, then $\bar t_k=\min\{1,2t_{k-1}\}\geq\min\{1,T\}$, and hence $t_k\geq\min\{1,\frac T2\}\geq\min\{\frac12,\frac T2\}$. Since $t_{-1}=\frac12$, it follows by induction that
$$
t_k\geq\min\left\{1,\ \frac{1}{2}\min_{j\in\mathcal{J}}\left(\frac{(1-\alpha)(1+\beta_j)\,\rho^{\beta_j}\,\varepsilon^{1-\beta_j}}{L_j}\right)^{1/\beta_j}\right\}.
$$
If $t_k=1$, then $t_k\rho\|v^k\|^2=\rho\|v^k\|^2\geq\varepsilon^2/\rho$. Since $0<\varepsilon<1$ and $2\leq(1+\beta)/\beta$, we have $\varepsilon^2\geq\varepsilon^{(1+\beta)/\beta}$, which implies that $t_k\rho\|v^k\|^2=\rho\|v^k\|^2\geq\varepsilon^{(1+\beta)/\beta}/\rho$. Substituting this into \eqref{est-D}, we obtain \eqref{est-Dec}.

Now, let us consider the case where $t_k<1$. Since $t_k\geq\min\{1,T/2\}$, we have $t_k\geq T/2$, that is, $$t_k\geq \frac{1}{2}\min_{j\in\mathcal{J}}\left(\frac{(1-\alpha)(1+\beta_j)\,\rho^{\beta_j}\,\varepsilon^{1-\beta_j}}{L_j}\right)^{1/\beta_j}.$$
This implies that
\begin{eqnarray*}
    t_k\rho\|v^k\|^2&\geq& \frac{1}{2}\min_{j\in\mathcal{J}}\left(\frac{(1-\alpha)(1+\beta_j)\,\rho^{\beta_j}\,\varepsilon^{1-\beta_j}}{L_j}\right)^{1/\beta_j}\rho\|v^k\|^2\\
    &\geq& \frac{1}{2}\min_{j\in\mathcal{J}}\left(\frac{(1-\alpha)(1+\beta_j)\,\rho^{\beta_j}\,\varepsilon^{1-\beta_j}}{L_j}\right)^{1/\beta_j}\frac{\varepsilon^2}{\rho}\\
    &=& \frac{1}{2}\min_{j\in\mathcal{J}}\Big(c_j^{1/\beta_j}\,\varepsilon^{\frac{1+\beta_j}{\beta_j}}\Big)\geq \frac{1}{2}\Big(\min_{j\in\mathcal{J}}c_j^{1/\beta_j}\Big)\varepsilon^\frac{1+\beta}{\beta}.
\end{eqnarray*}
Substituting this into \eqref{est-D}, we obtain \eqref{est-Dec}.
\end{proof}
Lemma~\ref{lem:decr-unif} guarantees a decrease of order $\varepsilon^{(1+\beta)/\beta}$ in every objective at each accepted step. Since $(1+\beta)/\beta$ increases as $\beta$ decreases, this decrease becomes smaller for small $\beta$, which reflects the fact that a smaller $\beta$ corresponds to a weaker smoothness assumption on the functions $f_j$. In the Lipschitz case, in which $\beta_j=1$ for all $j$, the decrease is of order $\varepsilon^2$.

We now bound the number of iterations required to reach an $\varepsilon$-Pareto critical point, under the following assumption.

\begin{assumption}\label{a:bound}
There exist $j_0\in\mathcal{J}$ and $F^{\mathrm{low}}_{j_0}\in\mathbb{R}$ such that $F_{j_0}(x)\geq F^{\mathrm{low}}_{j_0}$ for all $x\in\operatorname{dom}F$.
\end{assumption}

\begin{theorem}\label{complexity}
Suppose that Assumptions~\ref{a1q} and~\ref{a:bound} hold, and let $\beta$ and $c_j$ be as in Lemma~\ref{lem:decr-unif}. Then Algorithm~\ref{alg:bcdcrq} stops at an $\varepsilon$-Pareto critical point after at most $\lfloor N_e\rfloor$ iterations, where
$$
  N_e\coloneqq\frac{F_{j_0}(x^0)-F^{\mathrm{low}}_{j_0}}{c}\,\varepsilon^{-(1+\beta)/\beta}\quad\text{and}\quad c\coloneqq\alpha\min\Big\{\dfrac{1}{\rho},\ \dfrac{1}{2}\min_{j\in\mathcal{J}}c_j^{1/\beta_j}\Big\}.
$$
\end{theorem}
\begin{proof}
    By Lemma~\ref{lem:decr-unif}, if Algorithm~\ref{alg:bcdcrq} has not stopped before computing $x^k$, then
$$
  F_j(x^{l})\leq F_j(x^{l-1})-c\,\varepsilon^{(1+\beta)/\beta},\qquad j\in\mathcal{J},
$$
for every $l=1,2,\ldots,k$. Summing these inequalities for $j=j_0$ and using Assumption~\ref{a:bound}, we obtain
$$
  F^{\mathrm{low}}_{j_0}\leq F_{j_0}(x^k)\leq F_{j_0}(x^0)-k\,c\,\varepsilon^{(1+\beta)/\beta},
$$
that is, $k\leq N_e$.
Hence, the number of iterations is finite and, by Theorem~\ref{teo:welldef}, the algorithm stops at an $\varepsilon$-Pareto critical point after at most $\lfloor N_e\rfloor$ iterations.
\end{proof}

Theorem~\ref{complexity} bounds the number of iterations, not the number of evaluations of $F$, which also includes the trial points rejected in Step~5. Theorem~\ref{te.3} bounds the latter. We count as one evaluation of $F$ the computation of $F_1(x),\ldots,F_m(x)$ at one point $x$.

\begin{theorem}\label{te.3}
	Suppose that the assumptions of Theorem~\ref{complexity} hold, let $N_e$ be as in Theorem~\ref{complexity}, and let
	$t_{\min}\coloneqq\min\Big\{1,\ \frac{1}{2}\min_{j\in\mathcal{J}}\Big(\frac{(1-\alpha)(1+\beta_j)\,\rho^{\beta_j}\,\varepsilon^{1-\beta_j}}{L_j}\Big)^{1/\beta_j}\Big\}$. Then Algorithm~\ref{alg:bcdcrq} requires at most
	\begin{equation}\label{03.1} 2N_e+\log_2(1/t_{\min})+1
	\end{equation}
	evaluations of $F$, including the evaluation at $x^0$.
\end{theorem}
\begin{proof}
Let $N$ be the number of iterations performed by the algorithm, so that $N\leq N_e$ by Theorem~\ref{complexity}. Besides the evaluation at $x^0$, the algorithm evaluates $F$ only at the trial points of Step~5, since the values $F_j(x^k)$ in \eqref{decF} are those computed at $x^0$ or at the trial point accepted at iteration $k-1$. If $N=0$, the algorithm evaluates $F$ only at $x^0$, and \eqref{03.1} holds. Let $N\geq1$ and $k\in\{0,\ldots,N-1\}$. At iteration $k$, the trial step sizes $\bar{t}_k,\bar{t}_k/2,\ldots,\bar{t}_k/2^{r_k}=t_k$ are tested, where $r_k\geq0$ is an integer, so $F$ is evaluated $r_k+1$ times. Since $\bar{t}_k\leq2t_{k-1}$ (for $k=0$, $\bar{t}_0=1=2t_{-1}$), we have
$$
r_k=\log_2\frac{\bar{t}_k}{t_k}\leq1+\log_2 t_{k-1}-\log_2 t_k.
$$
Summing over $k=0,\ldots,N-1$, the sum telescopes, and, by the proof of Lemma~\ref{lem:decr-unif}, $t_{N-1}\geq t_{\min}$. Hence,
$$
\sum_{k=0}^{N-1}(r_k+1)\leq2N+\log_2\frac{t_{-1}}{t_{N-1}}\leq2N+\log_2\frac{1}{2t_{\min}}=2N-1+\log_2(1/t_{\min}).
$$
Adding the evaluation at $x^0$ and using $N\leq N_e$, the total number of evaluations of $F$ is at most $2N_e+\log_2(1/t_{\min})$. The term $1$ in \eqref{03.1} covers the case $N=0$, in which $2N_e+\log_2(1/t_{\min})$ may be smaller than $1$.
\end{proof}

In the Lipschitz case, in which $\beta_j=1$ for all $j$, $t_{\min}$ does not depend on $\varepsilon$. Otherwise, $\log_2(1/t_{\min})$ is of order $\log(1/\varepsilon)$. In both cases, it is added to, not multiplied by, the bound $2N_e$, so the number of evaluations of $F$ is of order $\varepsilon^{-(1+\beta)/\beta}$, as is the number of iterations. This is a consequence of starting the backtracking at $\bar{t}_k=\min\{1,2t_{k-1}\}$. If it started at $1$ at every iteration, each iteration could require up to $\lfloor\log_2(1/t_{\min})\rfloor+1$ evaluations, and this factor would multiply $N_e$.

\begin{remark}\label{rem:fullstep}
Algorithm~\ref{alg:bcdcrq} takes block steps as long as some block $\mathcal{B}_i$ satisfies $\rho\|s_i(x^k;\rho)\|\geq\varepsilon$, and takes a step along $d^k$ only when all the blocks fail this test at the same point $x^k$. After such a step, it returns to block steps. When $q=1$, we have $U_1=I_n$ and $s_1(x^k;\rho)=d_\rho(x^k)$, so Step~6 is reached only if $\rho\|d_\rho(x^k)\|<\varepsilon$, in which case the algorithm stops, and the method reduces to the proximal gradient method of \cite{Tanabe2019Proximal} with the line search of Step~5. Theorems~\ref{complexity} and~\ref{te.3} give the same bounds for every partition, including $q=1$. Thus, the blocks do not change the worst-case order, and their purpose is to reduce the cost of a typical iteration (see also Remark~\ref{rem:blockconstants}). A block step requires only the partial gradients $\nabla_{(i)}f_j(x^k)$, $j\in\mathcal{J}$, and the solution of a subproblem in $n_i$ variables. A step along $d^k$ is taken only when all the blocks fail the test at the same point $x^k$. In that case, the full gradients $\nabla f_j(x^k)$ needed in Step~6 are assembled from the partial gradients computed in Step~3, so that no iteration requires more than one evaluation of the full gradients, and the additional work with respect to an iteration with $q=1$ is the solution of $q$ block subproblems whose sizes add up to $n$. Theorems~\ref{complexity} and~\ref{te.3} bound the number of iterations and of evaluations of $F$. The resulting savings in computational work depend on the problem and are examined numerically in Section~\ref{sec:numerical}. Finally, the freedom to redefine the partition after a step along $d^k$ can be used to group the variables according to the components of $d^k$, for instance, by placing the variables on which $|d^k_l|$ is largest in the same block.
\end{remark}

In the composite case, approximate criticality can also be expressed in terms of subdifferentials. For a proper convex function $g:\mathbb{R}^n\to\mathbb{R}\cup\{+\infty\}$ and $y\in\operatorname{dom}g$, let $\partial g(y)\coloneqq\{v\in\mathbb{R}^n\mid  g(z)\geq g(y)+\langle v,z-y\rangle \text{ for all } z\in\mathbb{R}^n\}$, and, for $S\subseteq\mathbb{R}^n$, let $\operatorname{dist}(0,S)\coloneqq\inf_{v\in S}\|v\|$.

The next result shows that the measure of Definition~\ref{def:epscritical} also certifies approximate criticality in this sense, at the point $x+d_\rho(x)$.

\begin{proposition}\label{prop:certificate}
Suppose that the gradients of the functions $f_j$ satisfy \eqref{eq:holder}. Let $x\in\operatorname{dom}F$, $\rho>0$, $d\coloneqq d_\rho(x)$ and $y\coloneqq x+d$. Then $y\in\operatorname{dom}F$, and there exists $\gamma\in\mathbb{R}^m_+$ with $\sum_{j\in\mathcal{J}}\gamma_j=1$ such that
$$
\operatorname{dist}\Big(0,\sum_{j\in\mathcal{J}}\gamma_j\big(\nabla f_j(y)+\partial h_j(y)\big)\Big)\leq\rho\|d\|+\max_{j\in\mathcal{J}}L_j\|d\|^{\beta_j}.
$$
In particular, if $x$ is $\varepsilon$-Pareto critical, then the right-hand side is at most $\varepsilon+\max_{j\in\mathcal{J}}L_j(\varepsilon/\rho)^{\beta_j}$.
\end{proposition}
\begin{proof}
Let $\psi_j(u)\coloneqq\langle\nabla f_j(x),u\rangle+\widetilde{h}_j(x+u)-\widetilde{h}_j(x)$, $j\in\mathcal{J}$, which are finite convex functions on $\mathbb{R}^n$. Since $x\in\mathcal{C}$, the objective function of \eqref{probminmaxfull} is
$$
\Phi(u)\coloneqq\max_{j\in\mathcal{J}}\psi_j(u)+\delta_{\mathcal{C}}(x+u)+\frac{\rho}{2}\|u\|^2 .
$$
Since $\Phi(d)\leq\Phi(0)=0$, we have $y\in\mathcal{C}=\operatorname{dom}F$. By Fermat's optimality condition and the sum rule of subdifferential calculus \cite[Theorems~3.63 and~3.40]{Beck2017FirstOrder}, the latter applicable because $\max_{j}\psi_j$ and $\frac{\rho}{2}\|\cdot\|^2$ are finite on $\mathbb{R}^n$, we obtain
$$
0\in\partial\Big(\max_{j\in\mathcal{J}}\psi_j\Big)(d)+N_{\mathcal{C}}(y)+\rho d,
$$
where $N_{\mathcal{C}}(y)=\partial\delta_{\mathcal{C}}(y)$ is the normal cone to $\mathcal{C}$ at $y$. By the max rule of subdifferential calculus \cite[Theorem~3.50]{Beck2017FirstOrder}, $\partial(\max_{j}\psi_j)(d)$ is the convex hull of the sets $\partial\psi_j(d)=\nabla f_j(x)+\partial\widetilde{h}_j(y)$ with $j$ active at $d$.

Hence, there exist $\gamma\in\mathbb{R}^m_+$ with $\displaystyle\sum_{j\in\mathcal{J}}\gamma_j=1$, $\xi_j\in\partial\widetilde{h}_j(y)$ and $\nu\in N_{\mathcal{C}}(y)$ such that
$$
-\rho d=\sum_{j\in\mathcal{J}}\gamma_j\big(\nabla f_j(x)+\xi_j\big)+\nu=\sum_{j\in\mathcal{J}}\gamma_j\big(\nabla f_j(x)+w_j\big),\qquad w_j\coloneqq\xi_j+\nu,
$$
where we used $\sum_{j\in\mathcal{J}}\gamma_j=1$. Since $\widetilde{h}_j$ is finite, the sum rule gives $\partial h_j(y)=\partial\widetilde{h}_j(y)+N_{\mathcal{C}}(y)$, so $w_j\in\partial h_j(y)$. Therefore,
$$
\Big\|\sum_{j\in\mathcal{J}}\gamma_j\big(\nabla f_j(y)+w_j\big)\Big\|\leq\rho\|d\|+\sum_{j\in\mathcal{J}}\gamma_j\|\nabla f_j(y)-\nabla f_j(x)\|\leq\rho\|d\|+\max_{j\in\mathcal{J}}L_j\|d\|^{\beta_j}.
$$
If $\rho\|d\|\leq\varepsilon$, then $\|d\|\leq\varepsilon/\rho$, which gives the last statement.
\end{proof}

In the composite case, the measure $\rho\|d_\rho(x)\|$ depends on $\rho$. When $\beta_j<1$ for some $j$, the term $\max_{j}L_j(\varepsilon/\rho)^{\beta_j}$ dominates for small $\varepsilon$. Thus, the stopping test $\rho\|d_\rho(x^k)\|\leq\varepsilon$ certifies approximate criticality in terms of subdifferentials only with a tolerance of order $\varepsilon^{\beta}$, where $\beta=\min_{j}\beta_j$. A tolerance $\bar\varepsilon$ in this sense is obtained by running the method with any $\varepsilon$ such that $\varepsilon+\max_{j}L_j(\varepsilon/\rho)^{\beta_j}\leq\bar\varepsilon$. The constants $L_j$ are needed only to choose $\varepsilon$, not by the method itself. For small $\bar\varepsilon$, such an $\varepsilon$ can be taken of order $\bar\varepsilon^{1/\beta}$, so that the bound of Theorem~\ref{complexity} becomes $\mathcal{O}(\bar\varepsilon^{-(1+\beta)/\beta^2})$ in terms of $\bar\varepsilon$.

We now compare the bounds of Theorems~\ref{complexity} and~\ref{te.3} with existing complexity results for first-order methods under H\"older or Lipschitz continuity of the gradients.

The order $\mathcal{O}(\varepsilon^{-(1+\beta)/\beta})$ obtained in Theorem~\ref{complexity} coincides with the order of the bounds established for first-order methods in scalar optimization under H\"older continuity of the gradient, such as those of the methods in \cite{Amaral2026Flexible},  \cite{Amaral2025Partially}, \cite{Martinez2017HighOrder}. In the multiobjective setting, it coincides with the bound obtained for the high-order model regularization method in \cite{Calderon2022HighOrder} with $p=1$ and with that of the universal nonmonotone line search method for problems with convex constraints in \cite{Pinheiro2025Universal}. It is also consistent with the bound of the partially derivative-free proximal method presented in \cite{Amaral2026PartiallyDerivativeFree}. In the Lipschitz case, in which $\beta_j=1$ for all $j$, the bound reduces to $\mathcal{O}(\varepsilon^{-2})$, which is the order of the multiobjective steepest descent method \cite{Fliege2019Complexity} and of the multiobjective proximal gradient method \cite{Tanabe2023Rates}. Therefore, the block structure of Algorithm~\ref{alg:bcdcrq} does not compromise the worst-case order of the number of iterations in comparison with these methods, at a cost per iteration discussed in Remark~\ref{rem:fullstep}.

The comparison with the proximal gradient method requires some care since the rates in \cite{Tanabe2023Rates} are stated in terms of the merit function
$$
w_\ell(x)\coloneqq\max_{y\in\mathbb{R}^n}\min_{j\in\mathcal{J}}\Big\{\langle\nabla f_j(x),x-y\rangle+h_j(x)-h_j(y)-\frac{\ell}{2}\|x-y\|^2\Big\},
$$
whereas our measure is $\rho\|d_\rho(x)\|$. Since $w_\rho(x)$ is minus the optimal value of \eqref{probminmaxfull}, the argument in the proof of Lemma~\ref{lem:armijo} gives $w_\rho(x)\geq\frac{\rho}{2}\|d_\rho(x)\|^2$ for every $x\in\operatorname{dom}F$. Combined with $w_\rho\leq\max\{1,1/\rho\}\,w_1$ \cite[Theorem~3.2(iii)]{Tanabe2023Rates}, this yields
$$
\big(\rho\|d_\rho(x)\|\big)^2\leq2\max\{1,\rho\}\,w_1(x)\qquad\text{for all }x\in\operatorname{dom}F.
$$
Hence, the bound $\min_{0\leq l\leq k-1}w_1(x^l)=\mathcal{O}(1/k)$ of \cite[Theorem~5.1]{Tanabe2023Rates}, obtained with unit steps and $\ell$ larger than the largest Lipschitz constant of the gradients $\nabla f_j$, implies that their method computes an $\varepsilon$-Pareto critical point, in the sense of Definition~\ref{def:epscritical}, within $\mathcal{O}(\varepsilon^{-2})$ iterations. Theorems~\ref{complexity} and~\ref{te.3} extend this guarantee in three directions. They allow H\"older continuous gradients ($\beta<1$), they use an Armijo-type line search that requires no knowledge of $L_j$ or $\beta_j$ and whose cost in evaluations of $F$ is bounded, and they hold for block steps, which are not covered by the analysis of \cite{Tanabe2019Proximal,Tanabe2023Rates}, since blockwise Pareto criticality does not imply Pareto criticality (Remark~\ref{rem:blockwise}).

\section{Numerical experiments}\label{sec:numerical}

This section illustrates the use of Algorithm~\ref{alg:bcdcrq} and reports its practical behavior. First, we show that the composite model encompasses the robust formulation of problems under uncertainty. Next, on a collection of composite problems with up to $5000$ variables, we verify the stopping criterion and the number of evaluations per iteration predicted by the theory, and we compare the cost of Algorithm~\ref{alg:bcdcrq} with that of its single-block counterpart.

\subsection{Application to robust multiobjective optimization}\label{subsec_robust_aplic}

Real-world multiobjective optimization problems are frequently subject to data perturbations and parameter uncertainty. Consider a multiobjective optimization problem under uncertainty, in which each objective function is affected by an uncertain parameter $z_j$ belonging to a known, nonempty uncertainty set $\mathcal{Z}_j \subseteq \mathbb{R}^n$ (which can be estimated), namely,
\begin{equation}\label{uncertain}
    \min_{x \in {\mathcal{C}}} (f_1(x) + \hat{h}_1(x, z_1), \ldots, f_m(x) + \hat{h}_m(x, z_m)),
\end{equation}
where, for each $j \in \mathcal{J}$, $f_j: \mathbb{R}^n \to \mathbb{R}$ satisfies Assumption~\ref{a1q} and $\hat{h}_j: \mathbb{R}^n \times \mathbb{R}^n \to \mathbb{R} \cup \{+\infty\}$ is proper, lower semicontinuous, and convex with respect to its first argument for every fixed $z_j \in \mathcal{Z}_j$.

The robust counterpart of problem \eqref{uncertain} is given by
\begin{equation}\label{robust:prob}
     \min_{x \in {\mathcal{C}}} (f_1(x) + \sup_{z\in \mathcal{Z}_1}\hat{h}_1(x, z), \ldots, f_m(x) + \sup_{z\in \mathcal{Z}_m}\hat{h}_m(x, z)).
\end{equation}
If we define$$h_j(x) \coloneqq \sup_{z_j \in \mathcal{Z}_j} \hat{h}_j(x, z_j) + \delta_{\mathcal{C}}(x), \quad j \in \mathcal{J},$$
then Problem~\eqref{P1} becomes a robust optimization problem in which the objectives are affected by uncertainty. For further details on the robust formulation of problems under uncertainty, see \cite{Chen2019Optimality,Tanabe2019Proximal} and the references therein.

We need to solve the block subproblem \eqref{probminmax} at a given iterate $x^k \in \text{dom } F$ and a given block $\mathcal{B}_i$, which is equivalent to solving the following constrained optimization problem
\begin{equation}\label{probztau}
\begin{aligned}
\min_{s \in \mathbb{R}^{n_{i}},\, \tau \in \mathbb{R}} \quad & \tau + \frac{\rho}{2} \|s\|^2 \\
\text{s.t.} \quad &\langle \nabla_{(i)} f_j(x^k), s \rangle + h_j(x^k + U_i s) - h_j(x^k) \le \tau, \qquad \forall j \in \mathcal{J}.
\end{aligned}
\end{equation}

In general, evaluating $h_j(x^k + U_i s)$ within the constraints requires solving an inner maximization problem for each candidate step $s$, which renders the subproblem intractable. However, when $\hat{h}_j$ and $\mathcal{Z}_j$ possess favorable convex structures, Lagrangian duality allows one to eliminate the inner supremum and obtain a single tractable formulation.

Specifically, assume that $\mathcal{C} = \mathbb{R}^n$ (if $\mathcal{C} \neq \mathbb{R}^n$, the constraint $x^k + U_i s \in \mathcal{C}$ is added to the  quadratic programming problem below), $\hat{h}_j(x, z_j) := \langle x, z_j \rangle$ (see~\cite{Tanabe2019Proximal}), and that each uncertainty set is a nonempty, bounded polyhedron given by
$\mathcal{Z}_j = \{ z_j \in \mathbb{R}^n \mid  A_j z_j \le b_j \},$
where $A_j \in \mathbb{R}^{d_j \times n}$ and $b_j \in \mathbb{R}^{d_j}$ for each $j \in \mathcal{J}$. Under these assumptions, for any point $y \in \mathbb{R}^n$, evaluating $h_j(y)$ is equivalent to solving the primal linear program

$$\max_{z_j \in \mathbb{R}^n} \langle y, z_j \rangle \quad \text{s.t.} \quad A_j z_j \le b_j.$$

Since $\mathcal{Z}_j$ is nonempty and bounded, the primal problem attains a finite optimal value and, by strong duality in linear programming, this value coincides with the optimal value of its dual problem
$$\min_{w_j \in \mathbb{R}^{d_j}} \langle b_j, w_j \rangle \quad \text{s.t.} \quad A_j^\top w_j = y, \quad w_j \ge 0.$$

Consequently, for $y = x^k + U_i s$, the inequality $h_j(x^k + U_i s) \le \eta_j$ holds if and only if there exists a dual vector $w_j \in \mathbb{R}^{d_j}$ satisfying $A_j^\top w_j = x^k + U_i s$, $w_j \ge 0$, and $\langle b_j, w_j \rangle \le \eta_j$. Substituting this characterization into the formulation above, we conclude that computing the block step $s_{(i)}^k$ in Algorithm~\ref{alg:bcdcrq} is equivalent to solving the following convex quadratic programming problem

$$\begin{aligned} \min_{s \in \mathbb{R}^{n_i},\, \tau \in \mathbb{R},\, w_1,w_2,\ldots, w_m} \quad & \tau + \frac{\rho}{2}\|s\|^2 \\ \text{s.t.} \quad & \langle \nabla_{(i)} f_j(x^k), s \rangle + \langle b_j, w_j \rangle - h_j(x^k) \le \tau, \qquad \forall j \in \mathcal{J}, \\ & A_j^\top w_j = x^k + U_i s, \qquad \forall j \in \mathcal{J}, \\ & w_j \ge 0, \qquad \forall j \in \mathcal{J}, \end{aligned}$$
where $w_j \in \mathbb{R}^{d_j}$ for each $j \in \mathcal{J}$ and $h_j(x^k)$ is computed only once at the current iterate $x^k$. This reformulation converts the block minimax subproblem into a standard convex QP in $(s, \tau, w)$, whose objective is strictly convex in $s$, so that the step $s^k_{(i)}$ is unique. This QP can be solved by standard quadratic programming solvers. Thus, Algorithm~\ref{alg:bcdcrq} can be applied to the robust counterpart under polyhedral uncertainty.

Note that the quadratic program above retains the $n$ equality constraints $A_j^\top w_j = x^k + U_i s$ for each objective, so that its size does not decrease with the block size. The block structure is fully exploited when $h_j$ is separable, which occurs under box uncertainty. Indeed, if $\mathcal{Z}_j = \{z_j \in \mathbb{R}^n \mid \|z_j\|_\infty \le \delta_j\}$ with $\delta_j > 0$, then, since the $\ell_1$ norm is the dual of the $\ell_\infty$ norm,
$$h_j(x)=\sup_{\|z_j\|_\infty\leq\delta_j}\langle x,z_j\rangle=\delta_j\|x\|_1,\qquad j\in\mathcal{J}.$$
In this case, no auxiliary variables are required. The robust counterpart is a composite problem with $\ell_1$ terms whose weights differ across the objectives, and the block subproblem involves only the variables of the block. Problems of this form are among the test problems in Section~\ref{subsec:performance}, which do not include the general polyhedral case.

\subsection{Comparison with the proximal gradient method}\label{subsec:performance}

We now evaluate Algorithm~\ref{alg:bcdcrq} on a collection of test problems with up to $5000$ variables. We address the following four questions.
\begin{enumerate}
    \item Whether the stopping criterion in Step~6 is met in practice, and with how many evaluations of $F$ per iteration (Theorems~\ref{complexity} and~\ref{te.3}).
    \item How frequently Step~6 is reached at a point that is not $\varepsilon$-Pareto critical, and whether this is due to the situation described in Remark~\ref{rem:blockwise}.
    \item How the cost of Algorithm~\ref{alg:bcdcrq} compares with that of the single-block method, in each problem class and for each choice of the convex part $h$.
    \item Whether either method systematically terminates at points dominated by the final points of the other.
\end{enumerate}
We first describe the methods, the test problems, and the performance measures, and then answer the four questions in order.

\subsubsection{Methods and test problems}\label{subsec:methods}

We compare Algorithm~\ref{alg:bcdcrq} with the method obtained by taking $q=1$, that is, a single block containing all variables, which we call the single-block method. In this case, Steps~3 and~6 compute the same step, Step~6 is reached only at an $\varepsilon$-Pareto critical point, and the method reduces to the proximal gradient method of~\cite{Tanabe2019Proximal} with the line search in Step~5. Both methods use the same parameters and implementation, so that the comparison isolates the effect of blocking. Algorithm~\ref{alg:bcdcrq} starts with $q=20$ contiguous blocks of equal size, and the number of blocks is kept fixed. In Step~2, the blocks are chosen in cyclic order, starting from the block following the one of the last accepted step. Since $\Omega$ is reset after each accepted step, Step~6 is reached only when all $q$ blocks fail the test in Step~3 at the same point.

After each step along $d^k$, the partition is redefined as follows. The indices $l \in \{1, \dots, n\}$ are sorted in decreasing order of $|d^k_l|$ (ties broken by index), and this list is split into $q$ consecutive groups containing $\lceil n/q \rceil$ or $\lfloor n/q \rfloor$ indices each. The cyclic order then restarts at the block containing the index of the largest $|d^k_l|$. In this way, the coordinates with the largest full-space step components are grouped in the first block to be tested.

In both methods, the backtracking line search in Step~5 starts at $\bar{t}_k=\min\{1,2t_{k-1}\}$, where $t_{k-1}$ is the last accepted step size, whether along a block step or along $d^k$. We use $\rho=1$, $\alpha=10^{-4}$, and $\varepsilon=10^{-4}\,\rho\|d_\rho(x^0)\|$ in all runs. No parameter was tuned per problem family.

Since every $h_j$ in the test problems is separable, the subproblems in Steps~3 and~6 share the same structure, and both are solved via their dual problem over the unit simplex. For fixed multipliers, the minimizer is given in closed form by soft-thresholding followed by projection onto the box. The dual problem is one-dimensional when $m=2$, in which case it is solved by bisection (in closed form when $h\equiv0$), and it is solved by an active-set Newton method when $m=3$. The dual solver terminates when the duality gap of the subproblem is at most $10^{-12}\max\{\frac{\rho}{2}\|s\|^2,|\theta|\}$, where $s$ is the computed step and $\theta$ is the value at $s$ of the maximum appearing in the subproblem, or four times the rounding-error level of this gap, whichever is larger. The methods were implemented in Julia~1.12.1. Each run was performed in a single-threaded process pinned to one core.

The test problems take the form~\eqref{P1} with $m=2$ or $m=3$ objectives and are described in Table~\ref{tab:testproblems}. Each family is solved in three versions, which define the convex part $h$ and are presented in Table~\ref{tab:versoes}. We group the families into three classes. In the \emph{coupled regression} class (\texttt{lp\_sparse}, \texttt{lp\_dense}, and \texttt{lp\_blockdiag}, $12$ parameter configurations from Table~\ref{tab:testproblems}), the objectives couple the variables through the matrices $A_j$. In \texttt{lp\_blockdiag}, each dense block of $A_j$ corresponds to a block of the initial partition, so that the curvature differs across the initial blocks. In the \emph{separable} class (\texttt{holder3} and \texttt{linpow}, $3$ configurations), each $f_j$ is a sum of univariate functions. The third class consists of the nonconvex family \texttt{ff1}.

The families \texttt{linpow}, \texttt{ff1}, \texttt{lp\_sparse}, and \texttt{lp\_dense} are generated as the test problems in~\cite{Calderon2026Block}.
Each configuration was solved at two sizes, $n=5000$ and $n=1000$ (for \texttt{lp\_dense}, $n=1000$ and $n=300$). 
For each configuration, version, and size, we generated five instances with independent random data (\texttt{ff1} has no random data and yields a single instance), and each instance was solved from $40$ starting points ($200$ for \texttt{ff1}), drawn from the standard normal distribution (scaled like the instance data and projected onto $\mathcal{C}$ in the V2box version). This yields $456$ instances, of which $360$ are in the coupled regression class, $90$ in the separable class, and $6$ in \texttt{ff1}. A run consists of a method, an instance, and a starting point, giving $2\times19\,200=38\,400$ runs in total.

\begin{table}[!htbp]
\centering
\small
\begin{tabular}{@{}lcp{6cm}p{2.5cm}@{}}
\toprule
Class/Family & $m$ & Smooth functions $f_j$ & Structure \\
\midrule
\textit{Coupled regression}&&&\\[2mm]
\texttt{lp\_sparse} & 2 & $f_j(x)=\frac{1}{p}\|A_jx-b_j\|_p^p$, $p\in\{1.5,2\}$, sparse $A_j$, column groups scaled by up to $10^{c}$, $c\in\{0,1\}$ & uneven curvature if $c=1$ \\
\texttt{lp\_dense} & 2 & as above, dense $2n\times n$ matrix $A_j$, $10$ column groups scaled by up to $\gamma\in\{1,10\}$ & uneven curvature if $\gamma=10$ \\
\texttt{lp\_blockdiag} & 2 & as above, block-diagonal $A_j$ (one dense block per variable block) plus sparse coupling; block Lipschitz constants span $\sigma\in\{2,4\}$ orders of magnitude & strongly uneven curvature
\\\hline
\textit{Separable}&&&\\[2mm]
\texttt{holder3} & 3 & $f_j(x)=\frac{1}{1+\beta_j}\displaystyle\sum_{r}w_{j,r}|x_r-c^{(j)}_r|^{1+\beta_j}$, & separable, H\"older gradient ($\beta=(0.3,0.6,0.9)$) \\
\texttt{linpow} & 2 & $f_j(x)=\langle a_j,x\rangle+\frac{1}{p}\displaystyle\sum_{l}|x_l|^p$, $p=1.5$, with overlap $\omega\in\{0,0.5\}$ of the blocks assigned to each objective~\cite{Calderon2026Block} & separable, H\"older gradient ($\beta=0.5$) \\ \hline
\textit{Nonconvex}&&&\\[2mm]
\texttt{ff1} & 2 & $f_{1,2}(x)=1-e^{-\|x\mp a\|^2}$ (Fonseca--Fleming) & nonconvex, coupled \\
\bottomrule
\end{tabular}
\caption{Classes/Families of test problems. For $p\in(1,2)$, the gradient of $\frac{1}{p}\|\cdot\|_p^p$ is $(p-1)$-H\"older continuous.}\label{tab:testproblems}\end{table}

\begin{table}[!htbp]
\centering
\small
    \begin{tabular}{ll}
        \toprule
    Version  & $h_j$\\
    \midrule
V1  & $=0$ (smooth unconstrained problem) \\
V2box  & $=\delta_{\mathcal{C}}$, where $\mathcal{C}$ is a box chosen with some constraints active at the solutions\\
       V2l1 & $=\mu_j\|\cdot\|_1$ with $\mu_j=0.1\,j/m$, Section~\ref{subsec_robust_aplic} with $\delta_j=\mu_j$\\
       \bottomrule
    \end{tabular}
\caption{Versions in which each family is solved, defining the convex part $h$. On \texttt{ff1}, no constraint of the box is active at the final points of the runs.}\label{tab:versoes}
\end{table}

\subsubsection{Performance measures}\label{subsec:measures}

We measure the cost of a run by its \emph{work}, in units of a single pass through the data. One full gradient of $f$ and one full evaluation of $F$ each count as $1$. A block gradient counts as the fraction of the data it uses, namely, the fraction of variables in the block and, in the coupled regression class, the fraction of nonzero entries of the matrices $A_j$ located in the columns of the block. Evaluating $F$ at a trial point of a block step counts as the same fraction, since the implementation stores the residuals $A_jx-b_j$ (in the other families, the terms of the sums) and updates only the part that changes. Every $1000$ accepted steps, $F$ is recomputed from scratch, which counts as one full evaluation. In the separable class, a block gradient changes only when the variables in that block change, and is not recomputed otherwise. The work does not account for solving the subproblems or for the operations performed on each row of the residuals. It depends neither on the machine nor on its load.

A run that does not terminate within a work budget of $5\cdot10^4$ is stopped and counted as a failure. The unit of analysis is the instance. For each instance, the \emph{work ratio} is the geometric mean, over the starting points from which both methods terminated in Step~6, of the work of Algorithm~\ref{alg:bcdcrq} divided by the work of the single-block method starting from the same point. A ratio of $0.5$ means that Algorithm~\ref{alg:bcdcrq} required half the work of the single-block method, and a ratio of $2$ means twice as much. For each group of instances, we report the geometric mean of the work ratios of its instances, the smallest and largest among them, and the numbers of instances with a ratio below and above $1$. Instances for which no starting point was solved by both methods are excluded from the ratios. They appear in the counts of solved runs, which are reported separately.

Failures are included in the performance profiles~\cite{Dolan2002Benchmarking} of the work, in which each problem is an instance paired with a starting point and a failure is assigned an infinite cost. To compare the final points, we consider the pairs of runs of both methods that terminated in Step~6 from the same starting point and count the pairs in which one final point dominates the other, with a relative tolerance of $10^{-6}$ in each objective.

\subsubsection{Stopping test, line search, and steps along \texorpdfstring{$d^k$}{dk}}\label{subsec:step6}

Algorithm~\ref{alg:bcdcrq} terminated in Step~6 in $17\,202$ of its $19\,200$ runs, and the single-block method in $16\,392$. In all of them, the stopping condition $\rho\|d_\rho(x^k)\|\leq\varepsilon$ was confirmed at the final point, with $d_\rho$ recomputed from fresh gradients by the same subproblem solver. All other runs reached the work budget ($1\,993$ runs of Algorithm~\ref{alg:bcdcrq} and $2\,808$ of the single-block method), except for five runs of Algorithm~\ref{alg:bcdcrq} in which the backtracking line search in Step~5 failed to find an acceptable step size within $80$ reductions (\texttt{lp\_sparse}, $c=1$, $p=1.5$, V2box).

Lemma~\ref{lem:armijo} guarantees that the backtracking line search terminates, and we attribute these failures to rounding errors, although we did not verify this. They occurred after $104\,901$ to $272\,350$ iterations, at points where $\rho\|d_\rho\|$, recomputed in the same way, is between $2923$ and $4966$ times $\varepsilon$. In $48$ of the $38\,400$ runs, at least one subproblem terminated with a duality gap above $10^{-10}\max\{\frac{\rho}{2}\|s\|^2,|\theta|\}$ and one hundred times the rounding-error level, in at most $3.7\%$ of the subproblems of a run. These are all runs of Algorithm~\ref{alg:bcdcrq} on the \texttt{holder3} family ($m=3$), in versions V2box and V2l1, and $47$ of them terminated in Step~6.

Theorem~\ref{te.3} bounds the number of evaluations of $F$ by twice the iteration bound plus a logarithmic term, and its proof yields the same factor of $2$ with respect to the number of iterations actually performed. This is what we observed. In the runs that terminated in Step~6, the number of points at which $F$ was evaluated, divided by the number of iterations, has a median of $2.000$ and a maximum of $2.012$ for Algorithm~\ref{alg:bcdcrq}, and a median of $2.006$ and a maximum of $2.200$ for the single-block method. For both methods, half of the trial points are rejected (the ratio of rejected points to tested points has a median of $0.50$), which corresponds to one rejection per iteration. The two evaluations per iteration therefore account for the factor of $2$ in this bound, which is attained.

Algorithm~\ref{alg:bcdcrq} reached Step~6 at a point that is not $\varepsilon$-Pareto critical in $18\,260$ of its $19\,200$ runs ($95\%$). Part of these visits could be attributed merely to the aggregation of the $q$ tests in Step~3. Indeed, in a single-objective problem with separable $h$, the full-space step is assembled from the block steps, $\|d^k\|^2=\sum_{i=1}^q\|s^k_{(i)}\|^2$, so that Step~6 can only be reached with $\rho\|d^k\|<\sqrt{q}\,\varepsilon$. A visit to Step~6 with $\rho\|d^k\|\geq\sqrt{q}\,\varepsilon$ is therefore possible only with multiple objectives, and is an instance of the situation described in Remark~\ref{rem:blockwise}, in which all block steps are small whereas the full-space step is not. Such a visit occurred in every one of the $18\,260$ runs. These visits account for $7.6\%$ of the visits to Step~6 at points that are not $\varepsilon$-Pareto critical ($1.8\%$ in the coupled regression class and $29\%$ in the separable class). The steps along $d^k$ are therefore necessary in almost every run, yet they make up a small fraction of the iterations. Across all runs, the median fraction of iterations that are steps along $d^k$ is $1.55\%$ ($1.35\%$ in the coupled regression class, $2.11\%$ in the separable class, and $3.51\%$ in \texttt{ff1}).

\begin{table}[!htbp]
\centering
\small
\begin{tabular}{@{}lcccc@{}}
\toprule
Class & Runs & V1 & V2box & V2l1 \\
\midrule
\multicolumn{5}{@{}l}{\texttt{Work ratio (instances with ratio below / above $1$)}} \\[2mm]
\textit{Coupled regression} & & $0.60$ ($81$ / $19$) & $0.86$ ($54$ / $36$) & $0.59$ ($84$ / $16$) \\
\quad $p=1.5$ & & $0.50$ ($50$ / $\phantom{0}0$) & $0.67$ ($37$ / $\phantom{0}3$) & $0.49$ ($50$ / $\phantom{0}0$) \\
\quad $p=2$ & & $0.72$ ($31$ / $19$) & $1.05$ ($17$ / $33$) & $0.71$ ($34$ / $16$) \\\hline
\textit{Separable} & & $0.89$ ($14$ / $16$) & $1.31$ ($\phantom{0}8$ / $22$) & $1.14$ ($\phantom{0}6$ / $24$) \\\hline
\textit{Nonconvex} & & $1.55$ ($\phantom{0}0$ / $\phantom{0}2$) & $1.65$ ($\phantom{0}0$ / $\phantom{0}2$) & $0.95$ ($\phantom{0}2$ / $\phantom{0}0$) \\\hline
All & & $0.67$ ($95$ / $37$) & $0.96$ ($62$ / $60$) & $0.69$ ($92$ / $40$) \\
\midrule
\multicolumn{5}{@{}l}{\texttt{Solved runs, Algorithm~\ref{alg:bcdcrq} / single-block method}} \\[2mm]
\textit{Coupled regression} & $4800$ & $4318$ / $3992$ & $3551$ / $3605$ & $4536$ / $3995$ \\
\quad $p=1.5$ & $2400$ & $2003$ / $1992$ & $1607$ / $1605$ & $2136$ / $1995$ \\
\quad $p=2$ & $2400$ & $2315$ / $2000$ & $1944$ / $2000$ & $2400$ / $2000$ \\\hline
\textit{Separable} & $1200$ & $1200$ / $1200$ & $1197$ / $1200$ & $1200$ / $1200$ \\\hline
\textit{Nonconvex} & $\phantom{0}400$ & $\phantom{0}400$ / $\phantom{0}400$ & $\phantom{0}400$ / $\phantom{0}400$ & $\phantom{0}400$ / $\phantom{0}400$ \\\hline
All & $6400$ & $5918$ / $5592$ & $5148$ / $5205$ & $6136$ / $5595$ \\
\bottomrule
\end{tabular}
\caption{Algorithm~\ref{alg:bcdcrq} versus the single-block method ($q=1$), by problem class and version of $h$. The work ratio is the geometric mean, across instances, of the instance work ratio (below $1$, Algorithm~\ref{alg:bcdcrq} is cheaper). Solved runs are those that terminated in Step~6. The Runs column reports the number per version and method.}
\label{tab:workratio}
\end{table}

\begin{table}[!htbp]
\centering
\small
\setlength{\tabcolsep}{4pt}
\begin{tabular}{@{}lcccc@{}}
\toprule
Family & Instances & V1 & V2box & V2l1 \\
\midrule
\texttt{holder3} & $10$ & $1.03$ [$0.79$, $1.53$] & $1.32$ [$0.95$, $2.18$] & $1.20$ [$0.96$, $1.41$] \\
\texttt{linpow}, $\omega=0$ & $10$ & $0.50$ [$0.30$, $0.74$] & $0.85$ [$0.64$, $1.23$] & $0.97$ [$0.76$, $1.17$] \\
\texttt{linpow}, $\omega=0.5$ & $10$ & $1.36$ [$1.02$, $1.91$] & $2.01$ [$1.63$, $2.71$] & $1.26$ [$1.05$, $1.36$] \\
\texttt{ff1} & $2$ & $1.55$ [$1.51$, $1.59$] & $1.65$ [$1.65$, $1.65$] & $0.95$ [$0.90$, $0.99$] \\
\texttt{lp\_sparse}, $c=0$ & $20$ & $0.83$ [$0.32$, $1.24$] & $0.71$ [$0.29$, $1.17$] & $0.79$ [$0.39$, $1.26$] \\
\texttt{lp\_sparse}, $c=1$ & $20$ & $0.55$ [$0.41$, $0.67$] & $1.08$ [$0.79$, $1.44$] & $0.47$ [$0.34$, $0.59$] \\
\texttt{lp\_dense}, $\gamma=1$ & $20$ & $0.85$ [$0.55$, $1.35$] & $0.69$ [$0.49$, $1.02$] & $0.91$ [$0.59$, $1.42$] \\
\texttt{lp\_dense}, $\gamma=10$ & $20$ & $0.75$ [$0.53$, $1.17$] & $0.92$ [$0.53$, $1.58$] & $0.68$ [$0.55$, $0.83$] \\
\texttt{lp\_blockdiag}, $\sigma=2$ & $20$ & $0.27$ [$0.21$, $0.39$] & $1.06$ [$0.52$, $1.73$] & $0.31$ [$0.21$, $0.46$] \\
\texttt{lp\_blockdiag}, $\sigma=4$ & $20$ & -- & -- & -- \\
\bottomrule
\end{tabular}
\caption{Work ratio by family and version of $h$ (both sizes and, in the coupled regression class, both values of $p$). Each entry is the geometric mean across instances and, in brackets, the smallest and largest instance work ratios. The Instances column reports the number per version. On \texttt{lp\_sparse} with $c=1$, V2box, the ratio is taken over the $10$ instances on which at least one starting point was solved by both methods. On \texttt{lp\_blockdiag} with $\sigma=4$, the single-block method solved no runs, so the ratio is undefined (dash).}\label{tab:families}
\end{table}

\begin{table}[!htbp]
\centering
\small
\begin{tabular}{@{}lccc@{}}
\toprule
Class & V1  & V2box & V2l1 \\
\midrule
\multicolumn{4}{@{}l}{\texttt{Work, Algorithm~\ref{alg:bcdcrq} / single-block method}} \\[2mm]
\textit{Coupled regression} & $1181$ / $2081$ & $2871$ / $2110$ & $1046$ / $1874$ \\\hline
\textit{Separable} & $2533$ / $2552$ & $2339$ / $1451$ & $\phantom{0}229$ / $\phantom{0}196$ \\\hline
\textit{Nonconvex} & $\phantom{00}33$ / $\phantom{00}22$ & $\phantom{00}31$ / $\phantom{00}20$ & $\phantom{000}4$ / $\phantom{000}6$ \\
\midrule
\multicolumn{4}{@{}l}{\texttt{Iterations, Algorithm~\ref{alg:bcdcrq} / single-block method}} \\[2mm]
\textit{Coupled regression} & $\phantom{0}4932$ / $690$ & $12\,798$ / $701$ & $4146$ / $621$ \\\hline
\textit{Separable} & $10\,568$ / $849$ & $13\,014$ / $481$ & $1280$ / $\phantom{0}66$ \\\hline
\textit{Nonconvex}  & $\phantom{00}176$ / $\phantom{0}10$ & $\phantom{00}154$ / $\phantom{00}9$ & $\phantom{00}22$ / $\phantom{00}2$ \\
\bottomrule
\end{tabular}
\caption{Absolute costs of each method, by problem class and version of $h$. Each entry is the median, across the pairs of runs of both methods that terminated in Step~6 from the same starting point, of either the work (in passes through the data) or the number of iterations. The medians pool families and sizes with very different costs and do not reproduce the ratios in Table~\ref{tab:workratio}, which are geometric means of per-instance ratios.}\label{tab:abscost}
\end{table}

\subsubsection{Cost and final points}\label{subsec:cost}

Tables~\ref{tab:workratio} and~\ref{tab:families} report the work ratios, and Table~\ref{tab:abscost} reports the absolute costs. In the coupled regression class, Algorithm~\ref{alg:bcdcrq} required, on average, $0.60$ of the work of the single-block method in the smooth version and $0.59$ in the version with $\ell_1$ terms, and was the cheaper method on $81$ and $84$ of the $100$ instances included in each of these ratios, respectively. The gain is larger when the gradients are only H\"older continuous. For $p=1.5$, the ratios for these two versions are $0.50$ and $0.49$, and Algorithm~\ref{alg:bcdcrq} was cheaper on all $100$ instances, whereas for $p=2$, they are $0.72$ and $0.71$. The gain is also larger when the curvature varies across blocks. On \texttt{lp\_blockdiag} with $\sigma=2$, the ratios are $0.27$ in version V1 and $0.31$ in version V2l1, below $1$ on all $20$ instances of each version. 
On \texttt{lp\_blockdiag} with $\sigma=4$, whose blocks have Lipschitz constants spanning four orders of magnitude, the single-block method solved none of its $2400$ runs within the work budget, whereas Algorithm~\ref{alg:bcdcrq} solved $318$ of the $800$ runs in version V1 and $536$ of the $800$ in version V2l1.

In absolute terms, the median work of each method in this class exceeds one thousand passes through the data (Table~\ref{tab:abscost}). In version V1, the median work is $1181$ for Algorithm~\ref{alg:bcdcrq} and $2081$ for the single-block method, and the median numbers of iterations are $4932$ and $690$, respectively. The iteration counts of the two methods are not directly comparable, since an iteration of Algorithm~\ref{alg:bcdcrq} is almost always a step in one of the $20$ blocks.

Since the dense blocks of \texttt{lp\_blockdiag} coincide with the blocks of the initial partition, we also compute the work ratios without this family, that is, over \texttt{lp\_sparse} and \texttt{lp\_dense}. They are $0.73$, $0.81$, and $0.69$ in versions V1, V2box, and V2l1, respectively. For $p=1.5$, they are $0.60$, $0.64$, and $0.58$, and Algorithm~\ref{alg:bcdcrq} was cheaper on $109$ of the $110$ instances. For $p=2$, they are $0.89$, $0.96$, and $0.83$, with $21$, $17$, and $24$ of the $40$ instances in each version below $1$, respectively. Thus, the reduction achieved with H\"older continuous gradients does not depend on \texttt{lp\_blockdiag}, whereas for Lipschitz continuous gradients, most of the reduction in Table~\ref{tab:workratio} comes from this family.

With the box constraint, the work ratio for the class is $0.86$, with $54$ out of $90$ instances below $1$, and the outcome varies from one family to another. For $p=1.5$, the ratio is $0.67$, and Algorithm~\ref{alg:bcdcrq} was cheaper on $37$ out of $40$ instances. For $p=2$, it is $1.05$, with $33$ out of $50$ instances above $1$. On \texttt{lp\_blockdiag} with $\sigma=2$, the ratio is $1.06$, with instances ranging between $0.52$ and $1.73$, and for $\sigma=4$, neither method solved any of its $800$ runs. On \texttt{lp\_sparse} with $c=1$, both methods fail on about half of the runs, and Algorithm~\ref{alg:bcdcrq} solved fewer runs than the single-block method ($351$ versus $407$, out of $800$). With the box constraint, Algorithm~\ref{alg:bcdcrq} performs more iterations. On the pairs of runs solved by both methods, its median iteration count increases from $4932$ in version V1 to $12\,798$ in version V2box, whereas that of the single-block method increases from $690$ to $701$. We did not identify the cause of this increase in the number of iterations.

In the separable class, a block step saves nothing beyond the gradients that do not need to be recomputed, and the block structure yields no gain. The two methods perform similarly in the smooth version ($0.89$, with $14$ instances below $1$ and $16$ above), while Algorithm~\ref{alg:bcdcrq} is more expensive in the composite versions ($1.31$ and $1.14$). By family, Algorithm~\ref{alg:bcdcrq} is cheaper on \texttt{linpow} with $\omega=0$ and more expensive on \texttt{linpow} with $\omega=0.5$ and on \texttt{holder3}. On \texttt{ff1}, it is more expensive in versions V1 and V2box ($1.55$ and $1.65$) and slightly cheaper in version V2l1 ($0.95$).

\begin{figure}[!htbp]
\centering
\includegraphics[width=\textwidth]{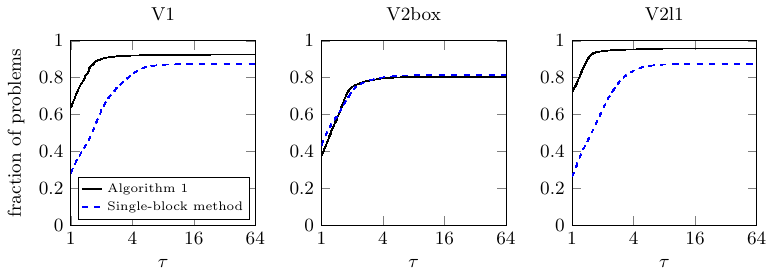}
\caption{Performance profiles for work (Dolan and Mor\'e~\cite{Dolan2002Benchmarking}), by version of $h$. Each problem is an instance paired with a starting point ($6400$ problems per version). For each $\tau\geq1$, the curve gives the fraction of problems solved by the method within at most $\tau$ times the work of the cheaper method on that problem.}\label{fig:profiles}
\end{figure}

Across the $386$ instances included in the ratios, the work ratio is $0.76$, with $249$ instances below $1$ and $137$ above, and Algorithm~\ref{alg:bcdcrq} solved $810$ more runs than the single-block method. The performance profiles in Figure~\ref{fig:profiles}, which include failures, show the same picture. Across the $19\,200$ problems, Algorithm~\ref{alg:bcdcrq} attained the smallest work on $58.0\%$ of them and the single-block method on $33.0\%$ (ties, which occur on $1.0\%$ of the problems, all of them in the version with $\ell_1$ terms, count for both methods). Algorithm~\ref{alg:bcdcrq} solved $86.6\%$ of the problems within at most twice the work of the cheaper method, versus $66.3\%$, and $89.6\%$ within the work budget, versus $85.4\%$. The gap is larger in the version with $\ell_1$ terms, where Algorithm~\ref{alg:bcdcrq} attained the smallest work on $72.2\%$ of the problems, versus $26.8\%$, and solved $95.9\%$ of them, versus $87.4\%$. In the version with the box constraint, the single-block method attained the smallest work slightly more often ($43.7\%$ versus $37.8\%$), and both methods solved roughly the same fraction of problems ($80.4\%$ for Algorithm~\ref{alg:bcdcrq} and $81.3\%$ for the single-block method).

Work combines gradients and evaluations of $F$. Counting only gradients, the ratio across all instances is $1.03$ ($0.88$ in the coupled regression class, versions V1 and V2l1). The remainder of the gain comes from evaluations of $F$ at trial points of block steps, which cost a fraction of a full evaluation. If each evaluation counts as one, regardless of block size, Algorithm~\ref{alg:bcdcrq} evaluates $F$ at $9.0$ times as many points as the single-block method.

Running time is less favorable to Algorithm~\ref{alg:bcdcrq}. The geometric mean of the running-time ratios is $2.74$ across all instances and lies between $2.07$ and $2.79$, depending on the version, in the coupled regression class. In this class, the ratio is smaller at the larger size across all three versions ($2.56$, $2.07$, and $1.96$, versus $3.05$, $3.08$, and $2.19$ at the smaller size). In absolute terms, on version V1 of this class, the median time is $3.7$ seconds for Algorithm~\ref{alg:bcdcrq} and $1.0$ second for the single-block method. There are two reasons for the discrepancy between work and running time. Algorithm~\ref{alg:bcdcrq} solves a subproblem for each block it tests, and hence many more subproblems. In addition, the work metric does not count the operations on the residual rows, which a block step performs on every row touched by the block.

The reported time is the wall-clock time of the method, excluding instance construction and final-point verification. Both methods are run sequentially in the same process for each instance and starting point, so they are subject to the same load. Each time comes from a single run and is subject to the usual variation of a few percent for such measurements. All the results of the runs reported in this section come from a single machine and a single version of the code. Because of rounding in fractional powers, the counts may vary slightly on other processors.

We compare the final points on the $16\,326$ pairs of runs in which both methods terminated in Step~6 from the same starting point. On $16\,292$ of them, neither final point dominates the other. On the remaining $34$ ($25$ of them on \texttt{ff1}), the final point of the single-block method dominates that of Algorithm~\ref{alg:bcdcrq}, and the converse never occurred. The largest relative difference between the values of an objective at the two final points has a median of $1.3\%$ and a $90$th percentile of $9.0\%$. Thus, neither method systematically terminates at points dominated by the final points of the other. In general, they terminate at different points of the Pareto critical set.

\begin{figure}[!htbp]
\centering
\includegraphics[width=\textwidth]{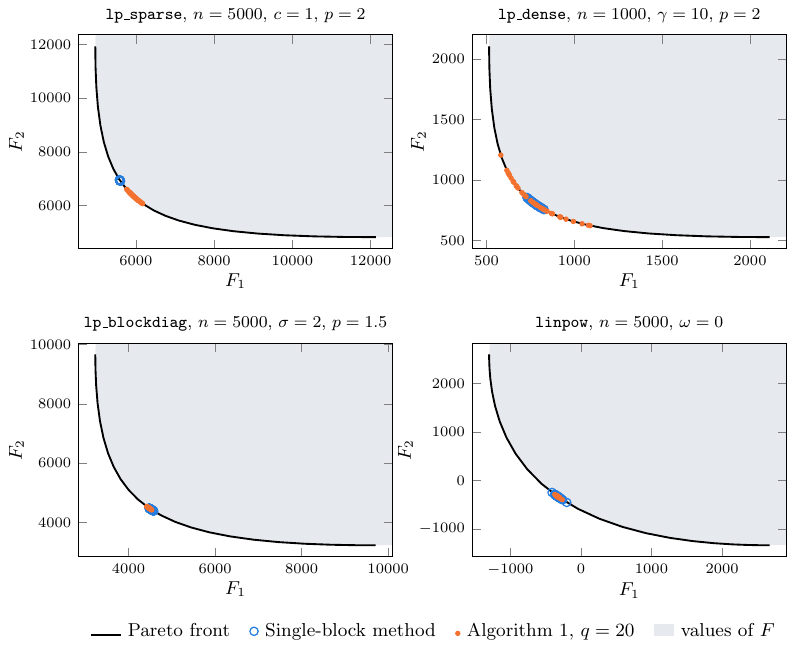}
\caption{Final points of both methods from the same $40$ starting points, on four instances of version V1. The shaded region is part of the image of $F$, and the black curve is the Pareto front.}\label{fig:fronts}
\end{figure}

Figure~\ref{fig:fronts} shows the final points of both methods on four instances of version V1 with $m=2$, one from each convex family with two objectives. Each of them is the first instance generated at the larger size for the configuration indicated above its panel, and all the $40$ runs of each method on it terminated in Step~6. At the scale of the figure, the final points of both methods lie on the Pareto front, which agrees with the fact that Pareto critical points of convex problems are weakly Pareto optimal (Section~\ref{preliminary}). They cover only part of the front, and the two methods do not always reach the same part. For \texttt{lp\_sparse} and \texttt{lp\_dense}, the figure shows the configuration in which the parts reached by the two methods differ the most in extent. In the other configurations of these families, the two parts are more alike, as in the two bottom panels. The theory guarantees that each run stops at an $\varepsilon$-Pareto critical point, and it gives no information on how the final points of different runs are distributed along the front. In these experiments, the starting points of an instance are drawn from a single distribution, so that the costs of the two methods can be compared, and they were not chosen to cover the front.

\subsubsection{Discussion}\label{subsec:discussion}

The experiments confirm that Algorithm~\ref{alg:bcdcrq} behaves as predicted by the theory. Whenever it terminates within the work budget, the final point is $\varepsilon$-Pareto critical. The line search costs two evaluations of $F$ per iteration, which is the factor in the bound of Theorem~\ref{te.3}, attained because half of the trial points are rejected. The steps along $d^k$ in Step~6 are also needed in practice. Every run that reaches Step~6 at a point that is not $\varepsilon$-Pareto critical has at least one visit explained only by the situation in Remark~\ref{rem:blockwise}, although most visits are consistent with the aggregation of the $q$ tests in Step~3. These steps account for a small fraction of the iterations. The method handles composite problems, with box constraints or $\ell_1$ terms, without any modification.

Compared with the single-block method, which is the proximal gradient method with the same line search, the blocks reduce the work, measured in passes through the data, on regression problems whose objectives couple the variables, with or without $\ell_1$ terms. The most robust result is obtained for gradients that are only H\"older continuous ($p=1.5$), where the work ratios for versions V1 and V2l1 are $0.50$ and $0.49$, and $0.60$ and $0.58$ without the \texttt{lp\_blockdiag} family, with reductions on almost all instances. With Lipschitz continuous gradients ($p=2$), the reduction comes mainly from that family, in which curvature varies across blocks, and the ratios without it are $0.89$ and $0.83$. Across both values of $p$, the ratios are $0.60$ and $0.59$ with that family and $0.73$ and $0.69$ without it. When the curvature varies by four orders of magnitude from one block to another, the single-block method solved none of the runs within the work budget, whereas Algorithm~\ref{alg:bcdcrq} solved part of them on versions V1 and V2l1. The blocks yield no gain on the separable problems or on \texttt{ff1}. With box constraints, the outcome depends on the problem. In the coupled regression class, there is a reduction for $p=1.5$ (ratio $0.67$) and none for $p=2$ ($1.05$), and Algorithm~\ref{alg:bcdcrq} takes more iterations than on the other versions, for a reason we have not identified. In our implementation, the advantage in work does not translate into running time, since the cost of the many small subproblems is considerable. The two methods stop, in general, at different points, and neither systematically stops at points dominated by those of the other.

The comparison isolates the effect of the blocks, which is why the reference is the single-block method. A comparison with other methods, such as the block method of~\cite{Calderon2026Block} on smooth problems ($h\equiv0$) and the accelerated proximal gradient method of~\cite{Tanabe2023Accelerated} on convex problems with Lipschitz continuous gradients, is beyond the scope of this work. Block-dependent regularization parameters, which would allow each block to adapt its step size to its own curvature, are a natural extension of the method and are left for future work.

\section{Conclusion}\label{sec12}

We presented a block coordinate descent method for composite multiobjective optimization problems, in which each objective is the sum of a continuously differentiable function with H\"older continuous gradient and a proper, lower semicontinuous, convex function. At each iteration, the method takes a step on a single block, computed by minimizing the maximum of regularized models of the objectives, followed by an Armijo-type line search that requires no knowledge of the H\"older constants. Since Pareto criticality with respect to every block does not imply Pareto criticality, the method resorts to a full-space step when all the block steps are small. This step provides the stopping test and, when it is not small, a search direction, after which the blocks may be redefined.

We proved that the method finds an $\varepsilon$-Pareto critical point in at most $\mathcal{O}(\varepsilon^{-(\beta+1)/\beta})$ iterations, which matches, in order, the bounds known for H\"older and Lipschitz smoothness in the scalar and multiobjective settings, each stated for its own criticality measure, and that the number of evaluations of $F$ has the same order, up to an additive term that is at most of order $\log(1/\varepsilon)$. These bounds hold for every partition into blocks, every rule for choosing the block in Step~2, and every redefinition of the partition after a full-space step. In particular, they are the same as for the single-block method, while each block step requires only the partial gradients and the solution of a subproblem in the variables of that block.

In our experiments on composite problems with up to $5000$ variables, the method stopped at $\varepsilon$-Pareto critical points in about $90\%$ of the runs, with about two evaluations of the objectives per iteration, and the full-space steps, although needed in almost every run, were a small fraction of the iterations. Compared with the single-block method, which is the proximal gradient method with the same line search, the method required less work, measured in passes through the data, on regression problems that couple the variables, with or without $\ell_1$ terms, especially when the gradients are only H\"older continuous and when the curvature varies widely from one block to another. This measure counts the evaluation of $F$ at a trial point of a block step as the fraction of the data that the step touches. When only the gradient computations are counted, the two methods have about the same cost. The blocks brought no gain on separable problems, and, with box constraints, the outcome depended on the problem family. In our implementation, the cost of the many small subproblems kept this advantage from appearing in the running time. Block-dependent regularization parameters, which would allow each block to adapt its step size to its own curvature, as done for smooth problems in~\cite{Calderon2026Block}, and acceleration techniques are natural directions for future research.

\section*{Statements and Declarations}

\bmhead{Acknowledgements} The authors thank the Laboratory of Continuous Optimization of the Institute of Mathematics, Statistics and Scientific Computing (IMECC), University of Campinas (Unicamp), for the computational resources made available for the numerical experiments.

\bmhead{Funding} V. S. Amaral was partially supported by the Conselho Nacional de Desenvolvimento Cient\'{\i}fico e Tecnol\'ogico (CNPq), grant 407147/2023-3, and E. H. M. Krulikovski by CNPq, grant 409837/2025-3.

\bmhead{Competing interests} The authors have no competing interests to declare that are relevant to the content of this article.

\bmhead{Author contributions} All authors contributed equally to this work. All authors read and approved the final manuscript.

\bmhead{Ethics approval and consent} Not applicable.

\bmhead{Data and code availability} The implementation of the methods, the generators of the test problems of Section~\ref{subsec:performance}, the scripts that run the experiments and analyze their results, and the results of all the runs reported in Section~\ref{subsec:performance} are available at \url{https://github.com/Souza-DR/AAKS2026-ProxBCD} (tag \texttt{paper-v1}).

\bibliography{sn-bibliography}% common bib file

\end{document}